\pdfoutput=1
\documentclass[11pt,reqno]{amsart}

\usepackage[a4paper,margin=28mm]{geometry}
\usepackage{amsmath,amssymb,booktabs,array,longtable,placeins}
\usepackage[T1]{fontenc}
\usepackage{lmodern}
\usepackage{tcolorbox,fancyvrb}
\newtcolorbox{Mtwo}{colback=gray!4,colframe=gray!55,boxrule=.4pt,
  arc=1mm,left=2mm,right=2mm,top=1.6mm,bottom=1.6mm,fontupper=\footnotesize}
\newcommand{\Minput}[1]{\par\noindent\texttt{i#1 :}\enspace}
\newcommand{\Moutput}[1]{\par\smallskip\noindent\texttt{o#1 =}\enspace}
\newcommand{\Mclass}[1]{\par\smallskip\noindent\texttt{o#1 :}\enspace}
\usepackage[hidelinks]{hyperref}
\newcommand{\PP}{\mathbb P}
\newcommand{\CC}{\mathbb C}
\newcommand{\ZZ}{\mathbb Z}

\newcommand{\OO}{\mathcal O}
\newcommand{\II}{\mathcal I}
\newcommand{\A}{\mathsf A}
\newcommand{\cC}{\mathcal C}

\newcommand{\cH}{\mathcal H}

\newcommand{\cB}{\mathcal B}

\newcommand{\cI}{\mathcal I}
\newcommand{\cP}{\mathcal P}
\newcommand{\pol}{\mathfrak b}

\DeclareMathOperator{\Pic}{Pic}
\DeclareMathOperator{\Hdg}{Hdg}
\DeclareMathOperator{\Hilb}{Hilb}
\DeclareMathOperator{\rk}{rk}
\DeclareMathOperator{\im}{im}
\DeclareMathOperator{\codim}{codim}

\DeclareMathOperator{\Sym}{Sym}
\newtheorem{theorem}{Theorem}
\newtheorem{proposition}[theorem]{Proposition}
\newtheorem{corollary}[theorem]{Corollary}
\newtheorem{lemma}[theorem]{Lemma}
\theoremstyle{remark}
\newtheorem{remark}[theorem]{Remark}
\newtheorem{example}[theorem]{Example}
\hypersetup{pdftitle={Rational surfaces in fourfolds of bidegree (2,2) and their associated double planes},pdfauthor={Giovanni Staglianò}}
\title[Rational surfaces in fourfolds of bidegree $(2,2)$]{Rational surfaces in fourfolds of bidegree $(2,2)$\\ and their associated double planes}
\author{Giovanni Staglian\`o}
\address{Dipartimento di Matematica e Informatica, Universit\`a degli Studi di Catania,
Viale A. Doria 5, 95125 Catania, Italy}
\email{giovanni.stagliano@unict.it}
\thanks{The author is partially supported by the PRIN 2022 project ``Unirationality, Hilbert schemes, and singularities'' (MUR, DD n.~104/2022 and DD n.~1401/2024; CUP E53C24002310006).}
\date{}
\begin{document}
\begin{abstract}
We construct twenty-one unirational families of rational fourfolds of bidegree $(2,2)$ in $\PP^2\times\PP^3$. The general member of each family contains an explicit rational surface which is a rational section of the quadric surface bundle given by the first projection. The closures of the families are components of codimension three of the Hodge loci of discriminants $28,32,\ldots,108$, and for a very general member the ambient classes and the class of the section generate the lattice of integral Hodge classes of degree four. The lines of the quadric fibres through the point of the section are parametrized by the double plane branched along the discriminant octic, and for a very general member their Pl\"ucker class and the canonical class generate the Picard group of this surface. We also give a catalogue of $202$ plane presentations of rational sections, each of which yields one of the twenty-one families.
\end{abstract}
\maketitle

\section{Introduction}

Let $X$ be a smooth hypersurface of bidegree $(2,2)$ in $\PP^2\times\PP^3$. The first projection gives a fibration in quadric surfaces over the plane, with discriminant a smooth octic for general $X$. If this fibration has a rational section, that is, if the generic quadric surface has a rational point, then projection from this point shows that $X$ is rational.

These hypersurfaces are natural first examples when studying rationality of four-dimensional hypersurfaces. In $\PP^5$ the first case after hyperplanes and quadrics is the cubic. In $\PP^n\times\PP^m$, where $n,m>0$ and $n+m=5$, a hypersurface of degree one in either set of variables is rational by projection. For the remaining bidegrees $(a,b)$, with $a,b\ge2$, the hypersurface is Fano, that is, $\OO(n+1-a,m+1-b)$ is ample, exactly when $a\le n$ and $b\le m$. Up to exchange of the factors this leaves $(2,2)$ and $(2,3)$ in $\PP^2\times\PP^3$.

Hassett, Pirutka and Tschinkel \cite{HPT18} proved that a very general fourfold of bidegree $(2,2)$ is not stably rational, whereas the rational members are dense in the Euclidean topology. Paulsen \cite{Paulsen} extended the density result to other quadric surface bundles over the plane. In the proof of density, the fourfolds admitting an integral Hodge class of odd degree on the quadric fibres form a countable union of loci of codimension at most three. The fourfolds containing a constant section $\PP^2\times\{p\}$ form one of these loci. In this paper we describe twenty further loci of this kind explicitly. For each of them we write down a rational section of the general member, and we determine the lattice of integral Hodge classes of a very general member.

This paper is a companion to \cite{VerraS}, where we studied the same questions for Verra fourfolds. The sections are constructed from plane presentations, and the families of fourfolds containing them are studied with the Macaulay2 package \emph{SpecialFanoFourfolds} \cite{SFF}.

Fibrations in quadric surfaces over the plane also arise from cubic fourfolds containing a plane, after blowing up the plane, and from Verra fourfolds. In these cases the discriminant curve is a sextic and the associated double plane is a K3 surface. Here the double plane $Y$ branched along the discriminant octic is a minimal surface of general type with $K_Y^2=2$ and $p_g(Y)=3$, so it lies on the Noether line $K^2=2p_g-4$ and is a Horikawa surface \cite{Horikawa}. Surfaces of this kind are also associated with complete intersections of three quadrics in $\PP^7$, whose discriminant curves are plane octics as well \cite{HPT2}. For some of these fourfolds the surface was recovered in \cite{RS23} from an explicit birational map. The function \texttt{associatedHorikawaSurface} of \emph{SpecialFanoFourfolds} computes it in both settings, see Section~\ref{doubleplane} for ours. In our setting an open subset of $Y$ parametrizes the lines in the quadric fibres through the point of the section. This gives an integral correspondence between $X$ and $Y$, which determines the Picard lattice of $Y$ for a very general member (Theorem~\ref{main}). Our families have codimension $p_g(Y)=3$, whereas for Verra fourfolds the double plane has a single holomorphic $2$-form and the analogous families are divisors.

We work over $\CC$. Put $P=\PP^2\times\PP^3$ and denote by $h_1,h_2$ the two hyperplane classes. Let $\pi$ be the first projection and $\cB\subset\PP H^0(\OO_P(2,2))=\PP^{59}$ the open subset where the discriminant octic is smooth. For $X\in\cB$ put
\[
 \A=\langle h_1^2,h_1h_2,h_2^2\rangle\subset H^4(X,\ZZ),\qquad
 \Hdg^4(X,\ZZ)=H^{2,2}(X)\cap H^4(X,\ZZ).
\]
The marked discriminant of a surface $S\subset X$ is $d=-\det\langle\A,[S]\rangle$, computed before saturation. We denote by $\cH_d$ the locus in $\cB$ where $\Hdg^4(X,\ZZ)$ contains a rank-four lattice of determinant $-d$ which contains $\A$ and is primitive in $H^4(X,\ZZ)$. Our families will have a generator modulo $\A$ of degree one on the quadric fibres. It is the class of a rational section of type $\tau=(1,b;\,(0,m_1),\ldots,(0,m_r))$, that is, the closure in $P$ of the graph of the map $\PP^2\dashrightarrow\PP^3$ given by four general forms of degree $b$ with multiplicity at least $m_i$ at general points $p_i$ (Section~\ref{search}).

\begin{theorem}\label{main}
For every $d=28,32,\ldots,108$ let $\tau_d$ be the plane presentation of discriminant $d$ in Table~\ref{firsttable}.
\begin{enumerate}
\item The closure of the locus of fourfolds containing a rational section of type $\tau_d$ is a unirational component $\cC_d$ of $\cH_d$ of codimension three in $\cB$. The general member of $\cC_d$ contains such a section and is therefore rational. The sections of type $\tau_d$ fill a dense open subset of a unirational component of $\Hilb(P)$.
\item For a very general $X\in\cC_d$, with section $S$, we have
\[
 \Hdg^4(X,\ZZ)=\A+\ZZ[S],\qquad \det\Hdg^4(X,\ZZ)=-d .
\]
\item For such $X$ and $S$, let $\sigma:Y\to\PP^2$ be the double plane branched along the discriminant octic of $X$, and put $D=K_Y=\sigma^*\OO_{\PP^2}(1)$. Through the point of $S$, a smooth fibre of $\pi$ contains two lines, one in each ruling, and these lines are parametrized by an open subset of $Y$. Let $A_S\in\Pic(Y)$ be their Pl\"ucker class, that is, the pullback of the hyperplane class of the Grassmannian of lines in $\PP^3$ in its Pl\"ucker embedding. Then
\[
 \Pic(Y)=\ZZ D\oplus\ZZ A_S,\qquad \det\Pic(Y)=-d .
\]
\item The twenty-one components are distinct. The component $\cC_{28}$ is the locus of fourfolds containing a constant section.
\end{enumerate}
\end{theorem}

Constant sections occur in \cite[Proposition~14 and Remark~15]{HPT18}. To our knowledge the other twenty components have not been described explicitly by families of rational sections with these integral lattices.

A general member of one of these components can contain quite different sections. Besides a constant section, a general fourfold in $\cC_{28}$ admits a section given by a pencil of conics through four points, one given by a net of quartics through twelve points, and one given by four sextics through twenty-four points. These are the first three entries of our catalogue, and the three surfaces have different degrees in the Segre embedding. More generally, we prove the following.

\begin{theorem}\label{catalogueprop}
Let $\tau$ be one of the $202$ plane presentations in Tables~\ref{cat1}--\ref{cat5}, and let $d$ be its marked discriminant. The closure of the locus of fourfolds containing a rational section of type $\tau$ is the component $\cC_d$ of Theorem~\ref{main}. Assertions (2) and (3) of Theorem~\ref{main} hold for a very general $X\in\cC_d$ and a section $S$ of type $\tau$.
\end{theorem}

\subsection*{Outline of the proofs}
The construction of the twenty-one families uses only the presentations in Table~\ref{firsttable}. The normal sequence gives a lower bound of three for the codimension, and \texttt{parameterCount} gives the opposite bound on a single example of each type (Section~\ref{incidence}). The two lines through the point of the section give an integral correspondence with the double plane, where we prove primitivity by Riemann--Roch (Section~\ref{lines}). Two further matrix ranks, computed from the same parameter count, suffice to identify the Hodge locus and determine the very general Hodge lattice (Section~\ref{rank}). For Theorem~\ref{catalogueprop} we construct the links between presentations with the same discriminant, either by separating a multiple point or by a reflection on a fixed fourfold (Section~\ref{comparisons}).

Sections~\ref{examples} and~\ref{bounds} illustrate the computations and discuss the range of the search.

\section{The search for surfaces}\label{search}

\subsection{Plane presentations}
Fix distinct points $p_1,\ldots,p_r$ of $\PP^2$ and integers $b,m_i>0$. Choose four plane forms $z=(z_0,\ldots,z_3)$ of degree $b$ with multiplicity at least $m_i$ at $p_i$. They define a rational map $[z]:\PP^2\dashrightarrow\PP^3$, and our surfaces are the closures of such graphs in $P$. The plane presentation is denoted by $\tau=(1,b;\,(0,m_1),\ldots,(0,m_r))$, as in \cite{VerraS}. We group equal pairs by exponents.

On the blow-up $g:S\to\PP^2$ at the points put
\[
 B=g^*\OO_{\PP^2}(1),\qquad M=bB-\sum_{i=1}^r m_i E_i,\qquad H=B+M,
\]
where the $E_i$ are the exceptional curves. The four forms are sections of $M$. If they induce a morphism $f:S\to\PP^3$ and $(g,f)$ is a closed embedding, we identify $S$ with its image in $P$, which is the closure of the graph of $[z]$. Then $B$ and $M$ are the pullbacks of the hyperplane classes of the two factors of $P$, and $H=B+M$ is the hyperplane class of $S$ in the Segre embedding $P\subset\PP^{11}$. In particular the equations of bidegree $(2,2)$ restrict to sections of $2H$. The condition for an equation $F\in H^0(\OO_P(2,2))$ to contain $S$ is simply
\begin{equation}\label{substitution}
                    F(x,z(x))=0 .
\end{equation}
On the smooth generic quadric over $\CC(\PP^2)$ this gives a rational point. Projection from it identifies $X=V(F)$ birationally over the plane with $\PP^2\times\PP^2$.

Put $P_e=H^0(\PP^2,\OO(e))$, $N_e=\dim P_e$, and $P_{i,j}=H^0(P,\OO(i,j))$. For each presentation we vary the ordered points, the four forms up to a common scalar, and the equation up to a scalar. We use the open set where the following conditions hold.
\begin{enumerate}
\item The points impose independent conditions on the plane forms of degree $b$ with multiplicities $m_i$, and on those of degree $2b+2$ with multiplicities $2m_i$. The second condition concerns $H^0(2H)$, since $2H=(2b+2)B-\sum_i2m_iE_i$. Indeed the restriction $F(x,z(x))$ of an equation of bidegree $(2,2)$ has degree $2b+2$ and vanishes to order $2m_i$ at $p_i$.
\item The forms give an embedding $(g,f)$ as above. The restriction
\[
 E_z:P_{2,2}\longrightarrow H^0(2H)\subset P_{2b+2},\qquad G\longmapsto G(x,z)
\]
is surjective and has nonzero kernel $K_z$.
\item For $[F]\in\PP K_z$, the octic $\Delta=(\det A=0)$, where $F=y^t A(x)y$ and $A$ is symmetric, is smooth and misses the $p_i$.
\end{enumerate}
As in the proof of \cite[Lemma~4]{VerraS}, smoothness of $\Delta$ excludes fibres of rank at most two, by the formula for the differential of the determinant. At a fibre of rank three this differential is a nonzero multiple of the differential in the base directions of $F$ at the vertex. Thus $X$ is smooth.

Here is a useful sufficient test for the embedding. Write $\II$ for the ideal sheaf generated by the four forms after untwisting and $\mathfrak a=\bigcap_i\mathfrak m_{p_i}^{m_i}$. We have $\II\subseteq\mathfrak a$. It suffices that the base scheme be finite of length $j=\sum_i\binom{m_i+1}{2}$. Indeed, then $\II=\mathfrak a$ and the graph is the blow-up of $\II$. Locally this is the blow-up of a power of the point ideal, hence the ordinary blow-up. We will also use a weaker test in Section~\ref{bounds}.

\subsection{Selecting the plane systems}
Put $h=h^0(M)$, $a=M^2=b^2-\sum_i m_i^2$ and $q=\dim K_z$. As in \cite[\S3.2]{VerraS}, substitution reduces the calculation to two interpolation problems. We get
\begin{equation}\label{counts}
 h=N_b-\sum_i\binom{m_i+1}2,\qquad
 q=60-N_{2b+2}+\sum_i\binom{2m_i+1}2.
\end{equation}
The three multidegrees of $S$ are $1,b,a$. In the Segre embedding its degree and sectional genus are
\[
 \deg S=1+2b+a,\qquad g(S)=1+\tfrac12(B+M)(B+M+K_S).
\]
To find sections contributing to a locus of codimension three we first require
\begin{equation}\label{filter}
 h\ge2,\qquad a\ge0,\qquad q\ge1,\qquad
 s:=\sum_i(2-m_i)-b\ge0 .
\end{equation}
The last inequality comes from the incidence calculation below. These conditions can all be tested before choosing a single point in the plane.

\subsection{The marked discriminant}
In the order $h_1^2,h_1h_2,h_2^2,[S]$ the intersection matrix is
\begin{equation}\label{gram}
 M_S=\begin{pmatrix}
 0&0&2&1\\0&2&2&b\\2&2&0&a\\1&b&a&S^2
 \end{pmatrix},\qquad S^2=4+2a+2\sum_i(m_i-1).
\end{equation}
Indeed, $c_1(X)=h_1+2h_2$ and $c_2(X)=h_1^2+6h_1h_2+2h_2^2$. The normal sequence gives the last entry using $c_2(S)=3+r$ and $K_S^2=9-r$. It follows that
\begin{equation}\label{discriminant}
 d=8S^2-8a-4(b-1)^2
   =28+4b^2+8b-8\sum_i\big((m_i-1)^2+1\big).
\end{equation}
Thus one can prescribe $d$ as well. Table~\ref{firsttable} gives one presentation for each of the twenty-one values in Theorem~\ref{main}. Only simple and double points are needed here.

\begin{table}[!htbp]\centering
\caption{A rational section for each component in Theorem~\ref{main}. Here $h=h^0(M)$ is the dimension of the space of plane forms in which the four forms are chosen, so that $n=4h-1+2r$, and $a=M^2=[S]h_2^2$ is the last multidegree of $S$. The numbers $n,q,t$ are defined in Proposition~\ref{normal}.}\label{firsttable}
\small\setlength{\tabcolsep}{3pt}\renewcommand{\arraystretch}{1.08}
\begin{tabular*}{\linewidth}{@{\extracolsep{\fill}}rrlrrrrrrrr@{}}
\toprule
ID&$d$&Plane presentation&$h$&$a$&$\deg S$&$g(S)$&$n$&$q$&$t$&$\rk M_F$\\
\midrule
2&28&$(1,4;\,(0,1)^{12})$&3&4&13&6&35&30&8&27\\
5&32&$(1,3;\,(0,1)^{7})$&3&2&9&3&25&36&4&21\\
10&36&$(1,4;\,(0,1)^{11})$&4&5&14&6&37&27&7&30\\
14&40&$(1,3;\,(0,1)^{6})$&4&3&10&3&27&33&3&24\\
26&44&$(1,4;\,(0,1)^{10})$&5&6&15&6&39&24&6&33\\
\addlinespace[1.5pt]
35&48&$(1,3;\,(0,1)^{5})$&5&4&11&3&29&30&2&27\\
49&52&$(1,4;\,(0,1)^{9})$&6&7&16&6&41&21&5&36\\
62&56&$(1,3;\,(0,1)^{4})$&6&5&12&3&31&27&1&30\\
80&60&$(1,4;\,(0,1)^{8})$&7&8&17&6&43&18&4&39\\
95&64&$(1,3;\,(0,1)^{3})$&7&6&13&3&33&24&0&33\\
\addlinespace[1.5pt]
113&68&$(1,4;\,(0,1)^{7})$&8&9&18&6&45&15&3&42\\
131&72&$(1,5;\,(0,2)^{2}\,(0,1)^{8})$&7&9&20&8&47&13&3&44\\
145&76&$(1,4;\,(0,1)^{6})$&9&10&19&6&47&12&2&45\\
161&80&$(1,5;\,(0,2)^{2}\,(0,1)^{7})$&8&10&21&8&49&10&2&47\\
171&84&$(1,4;\,(0,1)^{5})$&10&11&20&6&49&9&1&48\\
\addlinespace[1.5pt]
181&88&$(1,5;\,(0,2)^{2}\,(0,1)^{6})$&9&11&22&8&51&7&1&50\\
187&92&$(1,4;\,(0,1)^{4})$&11&12&21&6&51&6&0&51\\
194&96&$(1,5;\,(0,2)^{2}\,(0,1)^{5})$&10&12&23&8&53&4&0&53\\
198&100&$(1,6;\,(0,2)^{4}\,(0,1)^{7})$&9&13&26&11&57&1&1&56\\
\addlinespace[1.5pt]
201&104&$(1,7;\,(0,2)^{7}\,(0,1)^{8})$&7&13&28&14&57&1&1&56\\
202&108&$(1,8;\,(0,2)^{11}\,(0,1)^{8})$&4&12&29&17&53&4&0&53\\
\bottomrule
\end{tabular*}
\end{table}

\section{The incidence and the parameter count}\label{incidence}

For fixed $\tau$ let $\cP_\tau$ parametrize the ordered centres and the quadruple $z$ up to a common scalar. Denote by $\cI_\tau$ the incidence obtained by adding $[F]\in\PP K_z$. We impose the open conditions of Section~\ref{search} throughout. Write $\cH_\tau$ for the closure of the family of graphs in $\Hilb(P)$ and $\cC_\tau$ for the closure of the image of $\cI_\tau$ in $\cB$. Whenever nonempty, $\cP_\tau$ and $\cI_\tau$ are smooth, irreducible and rational. Indeed the two choices are made successively in the projectivizations of the kernels of the jet map in degree $b$ and of $E_z$.

The argument of \cite[Proposition~3]{VerraS} takes a particularly simple form here. The first projection is the blow-down itself. Once the centres have been ordered, only a common scalar in the four forms has to be discounted.

\begin{proposition}\label{normal}
Assume that $\cI_\tau$ is nonempty. Then $\cH_\tau$ is a unirational component of $\Hilb(P)$. At a pair $(S,X)$ put
\[
  n=h^0(N_{S/P}),\qquad q=h^0(\II_{S/P}(2,2)),\qquad t=h^0(N_{S/X}).
\]
We have $\dim\cH_\tau=n=4h-1+2r$. The image of the differential of $\cI_\tau\to\cB$ has codimension
\begin{equation}\label{codim}
               c=60-n-q+t=3-s+t=h^1(N_{S/X})\ge3 .
\end{equation}
In particular $\codim\cC_\tau$ is the general value of $c$, and $\cC_\tau$ has codimension three as soon as $c=3$ at one pair.
\end{proposition}
\begin{proof}
The differential of $g$ gives
\begin{equation}\label{blowup}
 0\longrightarrow f^*T_{\PP^3}\longrightarrow N_{S/P}
       \longrightarrow\bigoplus_i\OO_{E_i}(1)\longrightarrow0 .
\end{equation}
Indeed, in an affine chart of the blow-up one sees that its cokernel on $E_i$ is the constant tangent plane at $p_i$ modulo the tautological line. The Euler sequence and $H^1(M)=0$ give $h^0(f^*T_{\PP^3})=4h-1$ and $H^1(f^*T_{\PP^3})=0$. Hence $h^0(N_{S/P})=n$ and $H^1(N_{S/P})=0$. Varying the four forms gives all sections of the first term. Moving the centres gives all sections of the last, since these motions lift to variations of the forms by independence of the jets. This proves the assertion about the Hilbert scheme.

The image of $H^0(N_{S/P})\to H^0(2H)$ in the normal sequence
\begin{equation}\label{normalseq}
  0\longrightarrow N_{S/X}\longrightarrow N_{S/P}\longrightarrow\OO_S(2H)\longrightarrow0
\end{equation}
has dimension $n-t$. A variation of $F$ lifts to the incidence precisely when its restriction belongs to this image. Since $E_z$ is onto, its inverse image has dimension $q+n-t$, including the multiples of $F$. This gives the equalities in \eqref{codim} by \eqref{counts} and the vanishing just proved.

For the inequality recall that $K_X=\OO_X(-1,-2)$, and put $K=K_X|_S=-B-2M$. Twisting \eqref{normalseq} by $K$ and using $2H+K=B$, we obtain a boundary map
\begin{equation}\label{threeforms}
 H^0(\OO_S(B))\longrightarrow H^1(N_{S/X}\otimes K).
\end{equation}
It is injective because $H^0(N_{S/P}\otimes K)=0$. Indeed, after twisting, the terms on the right of \eqref{blowup} have degrees $1-2m_i<0$ on the exceptional curves. For the term on the left use the Euler sequence
\[
  0\to\OO_S(-B-2M)\to\OO_S(-B-M)^4\to f^*T_{\PP^3}\otimes K\to0 ,
\]
in which $H^0(-B-M)=0$, and $H^1(-B-2M)=0$ by duality and Kodaira vanishing, since $B+2M$ is ample. By adjunction $N_{S/X}^\vee\otimes K_S\simeq N_{S/X}\otimes K$, so Serre duality gives
\[
 h^1(N_{S/X})=h^1(N_{S/X}\otimes K)\ge h^0(\OO_S(B))=3 .
\]
The last assertion follows by generic smoothness, since the rank of the differential can only increase under generization.
\end{proof}

We recall how to obtain $t$ directly from the plane forms, cf.\ \cite[\S3.3, (8)]{VerraS}. Differentiate the four sets of jet conditions allowing the centres to move. Thus at a point of multiplicity $m$ the variation of each form, plus its directional derivative in the direction of motion of the point, has order at least $m$. On the solutions form the map
\begin{equation}\label{tangent}
  M_F:(\dot z,\dot p)\longmapsto\sum_{i=0}^3 F_{y_i}(x,z)\dot z_i,
                 \qquad t=n-\rk M_F .
\end{equation}
Indeed this is the map on sections in \eqref{normalseq} before quotienting by the scalar variation of $z$, which is in the kernel. Its values vanish to order $2m$ at the point, since in differentiating the doubled jets the term coming from translation is zero by \eqref{substitution}. This is the computation used by \texttt{parameterCount}. If the first three linear forms are allowed to vary as well, one discounts ten parameters, namely the eight projectivities of the source and the two scalars.

\section{The two lines and the integral lattices}\label{lines}

Let $X\in\cB$ contain a section $S$ as in Section~\ref{search}. The point of $S$ on a general quadric fibre lies on two lines, one in each ruling. We shall use these lines to transfer the question of primitivity of $\A+\ZZ[S]$ to a question about two divisors on the double plane.

Write $\sigma:Y\to\PP^2$ for the double cover branched along $\Delta$, $\iota$ for its involution and $R$ for the ramification curve. Since $\deg\Delta=8$ we have
\[
 \sigma_*\OO_Y=\OO\oplus\OO(-4),\quad K_Y=D=\sigma^*\OO(1),\quad
 R\sim4D,\quad D^2=2,\quad p_g(Y)=3,\quad q(Y)=0.
\]

\subsection{The Pl\"ucker class}\label{ramification}
The variety $\mathcal F\subset\PP^2\times\mathbb{G}(1,3)$ of lines in the fibres of $\pi$ is a $\PP^1$-bundle $p:\mathcal F\to Y$ in the \'etale topology \cite[p.~288, (B.1) and Proposition~B.5]{ABB}. A point of $Y$ over a smooth quadric specifies a ruling, and the fibre of $p$ consists of its lines. Thus $S$ gives a rational section $s:Y\dashrightarrow\mathcal F$ by choosing the line of that ruling through the point of $S$. We write $L$ for the Pl\"ucker class on $\mathcal F$ and $A_S=s^*L$. Divisor classes on $Y$ are determined off finitely many points.

The restriction of $A_S$ to $R$ has a simple description. Since $\Delta$ misses the centres, the point of $S$ is defined and smooth on each quadric cone over $\Delta$ (the section splits the differential of $\pi$). Both lines specialize to the line joining this point to the vertex. Thus $s$ is regular away from the inverse images of the centres. Indeed the closure of its graph there is finite and birational over a smooth surface.

To find the vertex, write $i:\Delta\hookrightarrow\PP^2$ and consider
\begin{equation}\label{resJ}
 0\longrightarrow\OO(-2)^4\xrightarrow{A}\OO^4\longrightarrow i_*J\longrightarrow0 .
\end{equation}
The matrix has corank one on $\Delta$, so $J$ is a line bundle there. By symmetry the radical in $\OO_\Delta^4$ is $J^\vee$. The induced nondegenerate form on $\OO_\Delta^4/J^\vee$ takes values in $\OO_\Delta(2)$. Taking determinants gives $J^2=\OO_\Delta(6)$. Thus $\alpha=J(-3)$ is two-torsion, and it is nontrivial since \eqref{resJ} gives
\begin{equation}\label{alpha}
                         H^0(\alpha(2))=H^0(J(-1))=0 .
\end{equation}
On $R\simeq\Delta$ the two vectors spanning the line come from $\OO_\Delta(-b)$ and $J^\vee$. Taking their exterior product gives, in additive notation,
\begin{equation}\label{Hrest}
           A_S|_R=bD|_R+J,\qquad DA_S=2(b+3),
\end{equation}
where we used $R\sim4D$ and $\deg J=24$. As in \cite[Proposition~5]{VerraS}, we remove the component along $D$ and put $\gamma=A_S-(b+3)D$. Thus $D\gamma=0$ and $\gamma|_R=\alpha$.

\subsection{The correspondence}\label{correspondence}
Laszlo's comparison of the primitive cohomologies gives an embedding of index two \cite[Theorem~11]{HPT2}. With a section we can work instead with the orthogonal complement of the fibre class $f_0=h_1^2$ modulo $f_0$. This gives an integral isomorphism in which we can follow the class of the section.

\begin{proposition}\label{integral}
The lines through the point of $S$ induce an isomorphism of integral Hodge structures
\[
       \Theta:\big(f_0^\perp/\ZZ f_0\big)(1)\longrightarrow H^2(Y,\ZZ).
\]
The intersection pairing before twisting corresponds to $(\beta,\beta')\mapsto\beta\cdot\iota^*\beta'$. The classes $h_1h_2$ and $h_2^2-2[S]$ map to $D$ and $4D-A_S$, respectively. In particular
\begin{equation}\label{gamma}
             D\gamma=0,\qquad\gamma^2=-d/2,\qquad\gamma|_R=\alpha,
\end{equation}
and the saturation indices of $\langle\A,[S]\rangle$ and $\langle D,\gamma\rangle$ are equal.
\end{proposition}
\begin{proof}
Let $\Gamma\subset Y\times X$ be the closure of the family of lines chosen by $s$. Denote integration along these lines by $\Theta:H^4(X,\ZZ)\to H^2(Y,\ZZ)$ and the transpose correspondence by $\Theta^*$. We have
\begin{equation}\label{invol}
                              \Theta\Theta^*=\iota^* .
\end{equation}
Indeed, the composition is a two-cycle supported on $Y\times_{\PP^2}Y$ \cite[\S16.1]{Fulton}. The only possible components are the diagonal and the graph of $\iota$, since the fibre product is finite over the plane. Their coefficients are computed on a general quadric, where the two sheets are locally separate. In $Y\times X\times Y$ the two conditions on the base points are transverse in the outer factors, leaving the intersection number of the lines on the quadric. It is zero in the same ruling and one in opposite rulings.

By the projective bundle formula on the family of lines,
\[
       \Theta(f_0)=0,\qquad \Theta(h_1h_2)=D,\qquad \Theta(h_2^2)=A_S .
\]
Thus $\Theta^*$ takes values in $f_0^\perp$, and \eqref{invol} gives surjectivity on the quotient. Both groups have rank $44$, since $b_4(X)=46$ \cite[p.~361]{HPT18} and $e(Y)=2e(\PP^2)-e(\Delta)=46$. Moreover $H^4(X,\ZZ)$ is free by weak Lefschetz and universal coefficients, and $f_0[S]=1$. Hence the quotient is free and the map is an isomorphism. The pairing follows from \eqref{invol} by adjunction, and the correspondence has type $(-1,-1)$.

To compute $\Theta[S]$, first use \emph{all} lines in the quadric fibres. Integrating $[S]$ along the universal line over $\mathcal F$ gives the divisor $B_S=\overline{s(Y)}$. Indeed, off the centres, in each ruling just one line meets the section, with multiplicity one on a smooth quadric. Over a cone there is still only one such line, and the fibres over the centres have codimension two in $\mathcal F$.

The family defining $\Theta$ is the pullback of the universal line by $s$ wherever $s$ is defined. Thus $\Theta[S]=s^*[B_S]$. This is the class of the normal bundle of the section of $p$, hence $s^*(-K_{\mathcal F/Y})$.

To compute it, let $\mathcal T$ be the tautological rank-two bundle on the Grassmannian. The threefold $\mathcal F$ is cut out in $\PP^2\times\mathbb{G}(1,3)$ by the restriction of the quadratic form to $\mathcal T$, a regular section of $\OO(2)\boxtimes\Sym^2\mathcal T^\vee$. Adjunction gives
\[
       K_{\mathcal F}=(-3p^*D-4L)+(6p^*D+3L)=3p^*D-L .
\]
We obtain
\begin{equation}\label{thetaS}
       \Theta[S]=s^*(L-2p^*D)=A_S-2D ,
\end{equation}
whence $\Theta(h_2^2-2[S])=4D-A_S$.

Finally $f_0,[S]$ span a unimodular plane. Subtracting $(x f_0)[S]$ from a class $x$ puts it in $f_0^\perp$. Modulo $f_0$, the remaining generators of the marked lattice are then $h_1h_2$ and $h_2^2-2[S]$. In particular
\begin{equation}\label{quotient}
 \frac{H^4(X,\ZZ)}{\A+\ZZ[S]}
 \simeq\frac{H^2(Y,\ZZ)}{\ZZ D+\ZZ(4D-A_S)}
 =\frac{H^2(Y,\ZZ)}{\ZZ D+\ZZ\gamma}.
\end{equation}
The orders of the torsion subgroups give the two indices. Since $1+\iota^*=\sigma^*\sigma_*$, the involution acts by $-1$ on $D^\perp$. Splitting off the plane of determinant $-1$ in \eqref{gram} now gives $-d=(-1)\cdot 2\cdot(-\gamma^2)$.
\end{proof}

\begin{corollary}\label{sat}
For $0<d<216$ both marked lattices are primitive. Moreover
\[
                   \rk\Hdg^4(X,\ZZ)=2+\rk\Pic(Y).
\]
\end{corollary}
\begin{proof}
The rank statement follows from Proposition~\ref{integral} by splitting off the two algebraic classes $f_0,[S]$ and applying the Lefschetz $(1,1)$ theorem. The Picard group is free by the same proposition and $q(Y)=0$.

Let $k$ be the index of $\langle D,\gamma\rangle$ in its saturation. Since $D^2=2$, we can choose a basis $D,V$ of the saturation with $\gamma=kV+a_0D$. Orthogonality gives $2a_0=-kDV$. If $k$ were even we would have
\[
                  \gamma=\tfrac{k}{2}(V-\iota^*V),
\]
contrary to $\gamma|_R=\alpha\ne0$. Thus $k$ is odd, $k\mid a_0$, and $\gamma=k\gamma_0$ with $D\gamma_0=0$. Since $\iota^*\gamma_0=-\gamma_0$, the restriction of $\gamma_0$ to $R$ has order dividing two and hence equals $\alpha$.

By \eqref{alpha}, restriction to $R\sim4D$ gives $H^0(2D+\gamma_0)=0$, since $(\gamma_0-2D)D<0$. By duality $H^2(2D+\gamma_0)=0$. Riemann--Roch gives
\begin{equation}\label{RR}
                 0\ge\chi(2D+\gamma_0)=6-\frac{d}{4k^2}.
\end{equation}
If $k\ge3$, then $d\ge216$. Now apply \eqref{quotient}.
\end{proof}

\section{The Hodge loci}\label{rank}

\subsection{Two rank computations}
The parameter count gives the dimension of our family. It remains to show that the local Hodge locus of $[S]$ is smooth of this dimension, and that no second class, independent of $[S]$ modulo $\A$, remains Hodge throughout the family. Both statements can be checked with the matrices of Section~\ref{incidence}.

At $(S,X)$ take the space of variations of $F$ which lift to the incidence, including multiples of $F$. By \eqref{tangent} it is
\[
           V=E_z^{-1}(\im M_F)\subset P_{2,2},\qquad \dim V=60-c.
\]
For $c=3$ we have $57$ basis elements. Multiply them by $x_0,x_1,x_2$ and take the span $P_1V$ of the $171$ products in the $100$-dimensional space $P_{3,2}$.

\begin{proposition}\label{rankfour}
Suppose $d>0$, $c=3$ and $\dim P_1V=99$ at a pair in $\cI_\tau$. Let $\lambda$ span the annihilator of $P_1V$. If
\begin{equation}\label{contract}
 L_\lambda:P_{2,2}\longrightarrow\CC^3,\qquad
 G\longmapsto\big(\lambda(x_0G),\lambda(x_1G),\lambda(x_2G)\big)
\end{equation}
has rank three, the locus where $[S]$ remains of type $(2,2)$ is smooth of codimension three at $X$. A very general member of $\cC_\tau$ has Hodge lattice of rank four.
\end{proposition}
\begin{proof}
We recall the description of the three local Hodge equations in this case. Since $H^{4,0}(X)=0$, a rational class remains Hodge precisely when it stays orthogonal to $H^{3,1}$. In the Jacobian ring $R(F)=\CC[x,y]/(\partial F)$ one has
\[
 H^{3,1}(X)=R(F)_{1,0}=P_1,\qquad
 H^{2,2}(X)\cap\A^\perp\simeq R(F)_{3,2}
\]
by \cite[Theorem~10.13]{BC} and \cite[p.~361]{HPT18}. The infinitesimal variation from the first space to the second in direction $G$ is multiplication by $G$ \cite[Corollary~2.5]{BG}. Thus if $\beta$ is a Hodge class orthogonal to $\A$, pairing with $\beta$ gives a linear form $\lambda_\beta$ on $P_{3,2}$, and the three equations have linear parts
\[
                     G\longmapsto\lambda_\beta(x_iG),\qquad i=0,1,2 .
\]
The form determines $\beta$ by nondegeneracy of the pairing.

Apply this to the projection of $[S]$ onto $\A^\perp$, which is nonzero since $d>0$. The section deforms along the incidence, so all three linear parts vanish on $V$. In other words $\lambda_\beta$ annihilates $P_1V$. The rank $99$ determines this form up to a scalar, and rank three in \eqref{contract} makes the three equations independent to first order. This proves smoothness.

These ranks persist on an open set of pairs, since $c\ge3$ and the class of the section gives $\dim P_1V\le99$. At a very general point of $\cC_\tau$ every rational Hodge class remains Hodge locally along $\cC_\tau$, since we may exclude the countably many proper Hodge loci on its smooth open part by \cite[Theorem~1.1 and Corollary~1.2]{CDK}. Choose a pair over such a point with the indicated ranks. The projection of every Hodge class gives a form annihilating the same $P_1V$, hence a multiple of $\lambda$. This leaves just one independent class besides the three ambient ones.
\end{proof}

\subsection{The computations}
\begin{lemma}\label{checks}
For each presentation in Table~\ref{firsttable} and in the catalogue, a general pair satisfies the open conditions of Section~\ref{search} and the hypotheses of Proposition~\ref{rankfour}. The numbers $n,q,t$ are as in the tables.
\end{lemma}
\begin{proof}
For each presentation we choose the points, four forms in the kernel of the jet map in degree $b$, and an equation in $K_z$. The two jet matrices have ranks $j$ and $l=\sum_i\binom{2m_i+1}{2}$. The base scheme is finite of length $j$. Substitution in the $60$ monomials of bidegree $(2,2)$ gives a matrix of rank $N_{2b+2}-l=60-q$. We check smoothness of $\Delta$ by its partial derivatives and $\det A(p_i)\ne0$ at the centres. In every row \eqref{tangent} gives $\rk M_F=57-q$, hence $c=3$. For example, ID~198 gives $(j,l,\rk E_z,\rk M_F)=(19,61,59,56)$.

The products of the $57$ basis elements of $V$ by the three variables give a $100\times171$ matrix of rank $99$. A generator of its left kernel gives $\lambda$, and the $3\times60$ matrix with entries $\lambda(x_i G)$, for $G$ running through the monomial basis of $P_{2,2}$, has rank three.

We made these computations in Macaulay2 over a finite field, as in \cite[Lemma~4]{VerraS}. Lift successively the centres, the forms and the equation. The kernels are locally free after inverting maximal minors, since the doubled jets bound the rank of $E_z$ from above. The computed minor of $M_F$ lifts, and \eqref{codim} gives the opposite bound in characteristic zero. Thus $V$ lifts as well. The rank of the products is at most $99$ by the class of the section, so the same argument lifts the kernel line and a nonzero minor of order three in \eqref{contract}.
\end{proof}

\subsection{Proof of Theorem~\ref{main}}
\noindent\emph{The two lattices.} For each $d$ take the presentation $\tau=\tau_d$ in Table~\ref{firsttable} and put $\cC_d=\cC_\tau$. The incidence is rational, and its image has codimension three by Lemma~\ref{checks} and Proposition~\ref{normal}. Proposition~\ref{normal} also proves the assertion on the Hilbert scheme, and projection from the section proves rationality.

By Proposition~\ref{rankfour}, a very general $X\in\cC_d$ has $\rk\Hdg^4(X,\ZZ)=4$, hence $\rk\Pic(Y)=2$ by Corollary~\ref{sat}. As $d<216$, Corollary~\ref{sat} shows that $\A+\ZZ[S]$ and $\ZZ D+\ZZ\gamma$ are saturated. Since $A_S=\gamma+(b+3)D$, it follows that $\Pic(Y)=\ZZ D\oplus\ZZ A_S$, with determinant $D^2\gamma^2=-d$ by \eqref{gamma}. This proves assertions (2) and (3).

\smallskip
\noindent\emph{The component.} To describe $\cH_d$ it suffices to keep track of a single integral vector up to sign. Indeed $\A$ is primitive by weak Lefschetz in homology and universal coefficients, and its matrix in \eqref{gram} is twice a unimodular matrix. If $K$ is a lattice defining $\cH_d$ and $x$ generates $K/\A$, then
\[
       w=2\operatorname{pr}_{\A^\perp}(x)\ \text{ is integral},\qquad
       w^2=4\,\frac{-d}{\det\A}=d/2 .
\]
For $x=[S]$ this is precisely the class corresponding to $\gamma$. Indeed \eqref{gram} gives
\[
       w=2[S]+(b-1-a)f_0-(b-1)h_1h_2-h_2^2,\qquad
       \Theta(w)=A_S-(b+3)D=\gamma .
\]
In general $K$ is recovered by saturating $\A+\ZZ w$. The space of pairs $(X,w)$ with $w$ a Hodge class in $\A^\perp$ of this square is finite over $\cB$ by \cite[Theorem~1.1]{CDK}, applied to $\A^\perp(2)$, which is polarized by the intersection form since $\A^\perp$ is primitive for $h_1+h_2$. The determinant of the saturation is locally constant under transport. Thus $\cH_d$ is closed and contains $\cC_d$.

At a very general point of $\cC_d$ the only possible lattice is the full Hodge lattice $\A+\ZZ[S]$. Hence the only choices of $w$ differ by sign and give the same local equations as $[S]$. By Proposition~\ref{rankfour} the germ of $\cH_d$ there is smooth of dimension $56$. This proves that $\cC_d$ is a component. The determinants of the very general Hodge lattices distinguish the twenty-one components.

\smallskip
\noindent\emph{Constant sections.} It remains to identify $\cC_{28}$. For ID~2 we have three independent quartics through twelve general points. Write $z_3=0$ after a change of coordinates. The eighteen products of the three quartics with the plane quadrics belong to the space of sextics through the points, of dimension $16$. Take two independent relations $G_1,G_2$ of bidegree $(2,1)$ involving $y_0,y_1,y_2$. The six products $y_iG_j$, $i<3$, are independent. Otherwise a relation $\ell_1(y)G_1+\ell_2(y)G_2=0$ would have independent coefficients and would force $G_1$ to have a linear factor in the $y_i$ with constant coefficients, contrary to independence of the quartics. With the $24$ multiples of $y_3$ this accounts for all $q=30$ equations. Hence
\[
                    F=y_3G_0+\ell_1(y)G_1+\ell_2(y)G_2 .
\]
A common zero of $y_3,\ell_1,\ell_2$ gives a constant section. The incidence of constant sections is irreducible of dimension $3+59-6=56$ and its projection is closed in $\cB$. The inclusion is therefore an equality. \hfill$\square$

\begin{remark}\label{odd}
Let $X\in\cC_d$ be very general, with a section $S$ of type $\tau_d$. For any rational section $T$, identified with the closure of its graph, we have $[T]\equiv k[S]$ modulo $\A$ by Theorem~\ref{main}(2). The integer $k$ is odd since $f_0[T]=f_0[S]=1$ and $f_0\A=2\ZZ$. Thus $T$ has marked discriminant $k^2d$, and $d$ is the least such discriminant.

Every odd $k$ occurs. Recall that $B_S\subset\mathcal F$ selects one line in each ruling of a general fibre. Conversely a rational section of $p$ gives one of $\pi$ by intersecting the lines over conjugate points of $Y$, as in \cite[\S3]{HT}. For any $e\in\ZZ$ take a general divisor
\[
                 B_T\in |B_S+p^*(e\gamma+mD)|,\qquad m\gg0 .
\]
It gives a rational section of $p$ since $\OO_{\mathcal F}(B_S)$ has degree one on the fibres. Indeed $p_*\OO_{\mathcal F}(B_S)$ has rank two and, after twisting by $e\gamma+mD$, is generated by its sections, so a general section vanishes at most at finitely many points of $Y$.

In the notation of Proposition~\ref{integral}, integrating $[T]$ over all lines and then restricting by $s$ gives
\[
            \Theta[T]=s^*[B_T]=\Theta[S]+e\gamma+mD .
\]
Here we can omit the finitely many points of indeterminacy of both sections. Since $[T]-k[S]\in\A$ has fibre degree $1-k$, its coefficient of $h_2^2$ is $(1-k)/2$. Applying $\Theta$ and comparing the coefficients of $\gamma$ gives
\[
                 1+e-k=(1-k)/2,\qquad k=2e+1 .
\]
\end{remark}

\subsection{The presentations of the catalogue}\label{catproof}
Let $\tau$ be a presentation of the catalogue, of marked discriminant $d$, and let $\cC_\tau$ be the closure of the locus of fourfolds containing a section of type $\tau$. The arguments given above for the codimension, the component assertion, primitivity and the Hodge lattice apply to every row of the catalogue by Lemma~\ref{checks}, since $d<216$ throughout. Thus $\cC_\tau$ is a component of $\cH_d$ of codimension three, and assertions (2) and (3) of Theorem~\ref{main} hold for a very general member of $\cC_\tau$ and a section of type $\tau$. As there, the determinant $-d$ of the very general Hodge lattice separates presentations with different marked discriminants. The equality $\cC_\tau=\cC_d$ is Proposition~\ref{same} below, which completes the proof of Theorem~\ref{catalogueprop}.

\section{Presentations with the same discriminant}\label{comparisons}

\begin{proposition}\label{same}
Two presentations of the catalogue give the same component if and only if they have the same marked discriminant. A general member of $\cC_d$ admits sections of all the types listed for $d$.
\end{proposition}
\begin{proof}
Different discriminants have already been distinguished in Section~\ref{catproof}. For each $d$ the links in the last column of the catalogue connect all rows to the representative in Table~\ref{firsttable}, regardless of orientation. For example, starting from ID~24 we can separate its triple point to obtain ID~25, or reflect the section on the same fourfold to obtain ID~29. We treat the two constructions in turn.

\smallskip
\noindent\emph{Separating a point.}
The $94$ links $\mathrm D$ replace a double point by two simple points. The $48$ links $\mathrm T$ replace a triple point by a double point and three simple points. For a link $\tau\to\tau'$ we start from a general pair $(z,F)$ of type $\tau$ and deform the four forms $z$. The issue is to deform $F$ with them, since the dimension $q$ of the space of equations drops.

Let $p$ be the point of multiplicity $m$ to be separated. Evaluating a basis of $K_z$ at $p$ gives a matrix with ten rows, one for each quadratic monomial in $y$. For each link we checked on one example that
\[
 \rho=\rk\big(\epsilon_p:K_z\longrightarrow H^0(\PP^3,\OO(2)),\ G\longmapsto G(p,y)\big)
       =\begin{cases}5&m=2,\\3&m=3.\end{cases}
\]
Indeed these ranks are maximal. By the length test of Section~\ref{search} the initial forms $z^{[m]}$ span the binary forms of degree $m$. Every quadric in the image contains the conic or twisted cubic parametrized by them, giving the bound $10-(2m+1)$. By \eqref{counts} the target dimension is $q'=q-\rho+1$. Thus the subspace of $K_z$ for which $G(p,y)$ is proportional to $F(p,y)$ has just the required dimension $q'$.

Choose affine coordinates $s,t$ centred at $p$ and Segre coordinates on the smooth quadric $X_p=V(F(p,y))$. For each local model $Z$ we list the set $E$ of its zeros away from the origin.
\[
\begin{array}{ccl}
 \mathrm D & Z=(s,t)\otimes(s-1,t) & E=\{(1,0)\},\\
 \mathrm T & Z=(s,t)\otimes(s^2-s,t^2-t) & E=\{(1,0),(0,1),(1,1)\}.
\end{array}
\]
We may take the top part of $Z$ to be $z^{[m]}$. Indeed the ruling degrees of the curve are $1,m-1$, up to exchange. A base-point-free pencil of binary quadrics is spanned by two squares, since a line tangent to the conic of squares consists of quadrics with a common factor. Both maps $Z$ dominate $X_p$, as the second factor varies along a general ray through the origin.

By independence of the jets, lift $Z-z^{[m]}$ modulo $\mathfrak m_p^m$ to four forms $R$ of degree $b$ respecting the other centres. Put
\[
          z_\delta=(I+C_\delta)z+\delta R .
\]
We choose a matrix $C_\delta$ regular at zero, with $C_0=0$, so that $z_\delta$ vanishes at $\delta e$ for $e\in E$. Indeed, after division by $\delta^m$ the errors in these equations vanish at zero and the evaluation matrix has rows $z^{[m]}(e)$ there. They are independent since the directions are distinct. This gives the required correction by linear algebra and proves independence of the new degree-$b$ jets. The order at $p$ is now $m-1$ and $\widetilde z_\delta(s,t)=\delta^{-m}z_\delta(\delta s,\delta t)$ specializes to $Z$.

To deform the equation impose two polynomial identities with coefficients regular at $\delta=0$,
\[
         G(x,z_\delta(x))=0,\qquad
         G\big((\delta s,\delta t),\widetilde z_\delta(s,t)\big)=0 ,
\]
using the affine chart at $p$ in the second. For $\delta\ne0$ the second is just the first in new coordinates, divided by $\delta^{2m}$. At zero the two conditions say $G\in K_z$ and $G(p,Z)=0$. By dominance the latter means $G(p,y)\in\CC F(p,y)$. Thus the combined matrix has kernel of dimension $q'$ at zero, containing $F$.

The kernel cannot be smaller for general $\delta$. Indeed $q'$ is the generic, hence minimum, kernel dimension on the irreducible bundle of target quadruples with independent degree-$b$ jets. Thus the combined matrix has constant rank near zero. Solving with a maximal minor nonzero at zero extends $F$ to an equation $F_\delta$. Over the minimum locus the target incidence is dense in the projectivized kernel bundle. Hence $[F]\in\cC_{\tau'}$, proving $\cC_\tau\subseteq\cC_{\tau'}$. Both closures are irreducible of dimension $56$, so they coincide.

\par\goodbreak\medskip
\noindent\emph{Reflection on a fixed fourfold.}
Here we construct one fourfold carrying both sections. Write $Q(y)=F(x,y)$ over $\CC(\PP^2)$ and $\pol$ for its polar form, normalized by $\pol(y,y)=2Q(y)$. The second intersection of the line joining $[z]$ and $[r]$ with the quadric is represented by
\[
         \Phi(z,r)=Q(r)z-\pol(r,z)r,\qquad
         \Phi(z,r+az)=\Phi(z,r).
\]
For the $32$ links $\mathrm R_k$ take $r=(1,0,0,0)$. For the seven links $\mathrm L$ put $b-1$ simple centres on a line $\ell=0$ and impose $z=\psi r+\ell r^\prime$, where $\psi$ has degree $b-1$ and cuts out these points on the line and $r$ consists of linear forms. Take $r$ of rank three, or of rank two vanishing at a further simple centre off the line if the number of triple points increases by one. In case $\mathrm L$ divide $\Phi(z,r)$ by $\ell^2$, since $\psi^2\Phi(z,r)=\ell^2\Phi(z,r^\prime)$ and $\ell$ does not divide $\psi$. The new degree is $b+2$ in either case.

Prescribe $[z]=[r]$ at $k$ further points (off the line for $\mathrm L$), where $k$ is the increase in the number of double points. Locally at each of these points we can subtract a multiple of $z$ from $r$ to make it vanish there. The displayed identity then gives order at least two for the new forms. At a common zero of $r,z$ off the line the order is at least three. For instance ID~198 gives ID~199 with $k=4$ and $r$ of rank two.

We made the following checks in Macaulay2 for each of the $39$ links. The interpolation for $z$ has full rank including the $k$ prescribed values and, for $\mathrm L$, two more values on the line. Together with the $b-1$ zeros these determine the restriction to the line. Thus we can lift the source preserving all conditions. After reflection the saturated base ideal is the intersection of the prescribed powers at the retained centres and new multiple points, and the ideals of the residual simple points. In case $\mathrm L$ no centre remains on the line. The residual points are transverse intersections of $Q(r)=0$ and $\pol(r,z)=0$ and lift after an \'etale base change. The prescribed orders and the computed length exclude further base points by semicontinuity. On both sections we repeated the tests of Lemma~\ref{checks}, obtaining $c=3$ and ranks $99$ and $3$. The same lifting argument applies.

It remains to see why one such fourfold suffices. Let $\Sigma\subset P$ be the closure of the family of joining lines. The two sections $S,S'$ are distinct since their degrees differ and the forms have no common factor. Over the generic point of every curve the joining line is not contained in the quadric, since the reflected forms have finite base scheme (use $\Phi(z,r^\prime)$ along $\ell=0$). Thus $\Sigma\cdot X$ consists of $S,S'$ with multiplicity one and possibly fibres over points, since every quadric fibre is irreducible. Restricting the ambient class of $\Sigma$ to $X$ gives
\[
                               [S]+[S']\in\A .
\]
Consequently $[S]$ remains Hodge precisely when $[S']$ does. Their common local Hodge locus is smooth of dimension $56$ by Proposition~\ref{rankfour}. Both incidences map into it with differential of rank $59-c=56$, so both images contain a neighbourhood of $X$ in this locus. Their closures coincide.

Finally, for fixed $d$ the finitely many dense open sets on which the respective sections exist have dense open intersection.
\end{proof}

\clearpage
\section{Computations with Macaulay2}\label{examples}

\subsection{Fourfolds of bidegree \texorpdfstring{$(2,2)$}{(2,2)} in \emph{SpecialFanoFourfolds}}
The function \texttt{surface} constructs a rational surface from a plane presentation. With the option \verb|ambient=>{2,3}| the surface is returned as a subvariety of $\PP^2\times\PP^3$. In the syntax of \texttt{surface}, \verb|[1,b]| gives the degrees of the two plane systems, \verb|(0,m)| a centre of multiplicities $0$ and $m$ for the two systems, and \verb|k:(0,m)| stands for $k$ such centres. The four forms are general in their linear system. Applied to such a surface, \texttt{specialFourfold} returns a general hypersurface of bidegree $(2,2)$ containing it. The following session constructs a member of the family of ID~10, the representative of discriminant $36$ in Table~\ref{firsttable}.
\begin{Mtwo}
\Minput{1}\verb|needsPackage "SpecialFanoFourfolds";|
\Minput{2}\verb|S = surface({[1,4],11:(0,1)},ambient=>{2,3});|
\Minput{3}\verb|X = specialFourfold S;|
\Minput{4}\verb|(discriminant X,parameterCount X)|
\Moutput{4}\((36,(3,(27,37,7)))\)
\end{Mtwo}
The second entry of \texttt{parameterCount} gives the numbers of Proposition~\ref{normal} in the order $(q,n,t)$. With two arguments, the input of \texttt{specialFourfold} can be given in either of two equivalent forms: a surface and a hypersurface of bidegree $(2,2)$ in $\PP^2\times\PP^3$, or a surface and a quadric section of a fivefold in $\PP^{11}$ projectively equivalent to the Segre embedding of $\PP^2\times\PP^3$. The package treats the two forms in the same way. If the second argument is the fivefold itself, a general quadric section containing the surface is chosen. For instance, the following lines construct another fourfold of the same family directly in $\PP^{11}$, where \texttt{ambientFivefold X} is the Segre fivefold containing $X$.
\begin{Mtwo}
\Minput{5}\verb|X1 = specialFourfold(surface X,ambientFivefold X);|
\Minput{6}\verb|discriminant X1|
\Moutput{6}\(36\)
\end{Mtwo}

\subsection{The associated double plane}\label{doubleplane}
For $X\in\cB$ with a rational section $S$, the function \texttt{associatedHorikawaSurface} returns the double plane
\[
  Y=\{w^2=\det A(x)\}\subset\PP(1,1,1,4),
\]
where $A(x)$ is the symmetric matrix of the quadric fibres, as in Section~\ref{search}. It also computes two curves on $Y$ in the classes $D$ and $A_S$ of Theorem~\ref{main}. The first is the inverse image of a general line of the plane. The second consists of the points of $Y$ whose line through the point of $S$ meets a fixed general line of $\PP^3$. The lines meeting a fixed line form a hyperplane section of the Grassmannian in its Pl\"ucker embedding, hence the class of the second curve is $A_S$. Here a line of the fibre over $x$ through the point of $S$ corresponds to the point $(x:w)$ of $Y$ such that its Pl\"ucker vector is an eigenvector with eigenvalue $w$ of the endomorphism $T(x)$ of $\Lambda^2\CC^4$ defined by $\Lambda^2A(x)$ and the wedge product. This endomorphism satisfies $T(x)^2=\det A(x)$. The numbers $D^2$ and $DA_S$ are lengths of zero-dimensional schemes on $Y$. Since $Y$ is smooth and $K_Y=D$, adjunction gives $A_S^2=2p_a-2-DA_S$, where $p_a$ is the arithmetic genus of the second curve. As $\OO_Y(1)=\OO_Y(D)$, the Hilbert function of this curve in the weighted coordinate ring equals $n\,DA_S+1-p_a$ for large $n$.

The object returned by \texttt{associatedHorikawaSurface} keeps the lattice $\langle D,A_S\rangle$. If $E$ is this object and $a,b$ are integers, then \verb|map(E,a,b)| is the rational map defined by the complete linear system $|aD+bA_S|$ and \verb|E(a,b)| is its image. The following session treats a section of type ID~24.
\begin{Mtwo}
\Minput{7}\verb|S = surface({[1,4],(0,3),5:(0,1)},ambient=>{2,3});|
\Minput{8}\verb|X = specialFourfold S;|
\Minput{9}\verb|associatedHorikawaSurface X|
\Moutput{9}surface in \(\mathbb{P}(1,1,1,4)\) defined by a form of degree \(8\)
\Mclass{9}ProjectiveVariety, Horikawa surface associated to \(X\)
\Minput{10}\verb|describe X|
\Moutput{10}\(\begin{aligned}[t]&\text{Hypersurface of bidegree }(2,2)\text{ in }\mathbb{P}^{2}\times\mathbb{P}^{3}
\\&\text{of discriminant }44 = -\det\left(\!\begin{array}{cccc}
0&0&2&1\\
0&2&2&4\\
2&2&0&2\\
1&4&2&12
\end{array}\!\right)
\\&\text{containing a rational surface of degree }11\text{ and sectional genus }3
\\&\text{cut out by }27\text{ hypersurfaces of degrees }{1}^{2}\ {2}^{25}
\\&\text{whose image in }\mathbb{P}^2\times\mathbb{P}^3\text{ has plane representation }(1,4;\,(0,3)\,(0,1)^{5})
\\&\star\ \text{The surface is a rational section of the quadric surface fibration over }\mathbb{P}^{2}
\\&\text{Associated Horikawa surface: double plane in }\mathbb{P}(1,1,1,4)\text{ branched along the discriminant octic}
\\&\text{Lattice }\langle D,A\rangle\text{ of the double plane: }\left(\!\begin{array}{cc}
2&14\\
14&76
\end{array}\!\right)\text{ (det = }{-44}\text{)}\ \checkmark\end{aligned}\)
\Minput{11}\verb|o9(-3,1)|
\Moutput{11}surface in \(\mathbb{P}^4\) cut out by \(4\) hypersurfaces of degree \(4\)
\Minput{12}\verb|(degree o11,sectionalGenus o11)|
\Moutput{12}\((10,10)\)
\end{Mtwo}
Here $b=4$ and $d=44$. The last line of \texttt{o10} gives $DA_S=14$ and $A_S^2=76$, as in row 24 of the catalogue, and the determinant is $-d$. For $L=A_S-3D$ we have $L^2=10$ and $LD=8$. Since $\chi(\OO_Y)=4$, Riemann--Roch gives $\chi(\OO_Y(L))=(L^2-LD)/2+4=5$, and indeed the map goes to $\PP^4$. Its image has degree $L^2=10$ and sectional genus $(L^2+LD)/2+1=10$.

\subsection{The catalogue and the software}\label{software}
The examples are numbered as in the archive of examples of \emph{SpecialFanoFourfolds} \cite{SFFExamples}. The archive is divided into sections according to the class of the fourfold. For instance, the Verra fourfolds of \cite{VerraS} form section~4, and the $202$ entries of the catalogue form section~5. The following lines replace the contents of the local archive with the archive of \cite{SFFExamples} and load the fourfold of ID~24.
\begin{Mtwo}
\Minput{13}\verb|A = localExamplesArchive();|
\Minput{14}\verb|importFrom("@",A);|
\Minput{15}\verb|X = example(24,5);|
\end{Mtwo}
The command \verb|store "@"| is a shortcut for the second line, and \texttt{example(i,5)} retrieves the $i$th entry of the catalogue.

The computations use Macaulay2~1.26.11, \emph{SpecialFanoFourfolds} version~2.8.2 and \emph{MultiprojectiveVarieties} version~2.7.3 \cite{M2,SFF,SpecialFanoFourfoldsSource}.\footnote{Before Macaulay2~1.27.01, the current versions of the packages can be installed with the file \texttt{downloadSFF.m2} in \cite{SFFExamples}.}

\clearpage
\section{Remarks on the search}\label{bounds}

\subsection{The upper bound for the plane construction}
Under the conditions of Section~\ref{search}, if $c=3$ for the general pair, we have $s=t\ge0$. If $P_m=\sum_i(m_i-1)(m_i-2)$, substitution in \eqref{counts} and \eqref{discriminant} gives
\[
\begin{aligned}
 5d+8q&=508+4(b-4)^2-16s-24P_m,\\
 d&=940-4b^2-40b-16q-48h-8s .
\end{aligned}
\]
For even $b\le8$ the first identity gives $5d\le564$ and $d\equiv4\bmod8$, whence $d\le108$. For odd $b\le8$ one has $5d\le536$ and $d\equiv0\bmod8$, so $d\le104$. For $b\ge9$ and $h\ge3$ the second identity gives $d\le96$. If $h=2$ the image of the section in $\PP^3$ is a line. Each exceptional curve must embed in this line, so all $m_i=1$ and $M^2=0$. Hence $2=N_b-b^2$ and $b=1,2$.

\subsection{Ordinary powers of the point ideals}
Suppose in addition that $\II_{p_i}=\mathfrak m_{p_i}^{m_i}$ at every centre. Then $m_i\le3$ because $\mathfrak m^m$ needs $m+1$ generators. Write $u,v,w$ for the numbers of simple, double and triple points, respectively. For $h\ge4$, eliminating $u$ by $s=u-w-b$ gives
\[
 h=(b^2+b+2)/2-s-3v-7w,\qquad
 q=54-2b^2-4b+3s+10v+24w .
\]
Since $3s+10v+24w\le(24/7)(s+3v+7w)$ we get
\[
                     1\le q\le (306-2b^2-16b)/7 .
\]
Thus $b\le8$. For $h\ge4$ the inequalities \eqref{filter} leave $203$ numerical candidates. For $b=2,\ldots,8$ their numbers are $1,5,16,35,57,62,27$, respectively. The search, carried out with the help of a computer with $b\le8$ and at most $29$ centres, produced $196$ of these types, together with two pencils and four nets. The $202$ entries refer to this construction. The following example illustrates the role of the assumption on the point ideals.

\begin{example}\label{degree9}
For the graph to be the blow-up of the points it suffices to have $\II^2=\mathfrak a^2$, since the two Rees algebras then have the same second Veronese subalgebra. Consider
\[
                (1,9;\,(0,4)^3,(0,2)^2,(0,1)^{15}).
\]
Four forms cannot generate the fourth power of the point ideal. Nevertheless for four general forms of degree nine with the prescribed multiplicities the base scheme of $\II^2$ has length $3\cdot36+2\cdot10+15\cdot3=173$. This is checked by taking the ten products of the four forms in pairs, including their squares. Thus $\II^2\subseteq\mathfrak a^2$ is an equality. The same tests as in Lemma~\ref{checks} give
\[
                h=4,\qquad a=10,\qquad (n,q,t)=(55,2,0),\qquad d=32 .
\]
This gives a presentation outside the catalogue. Whether it gives the same component as ID~5 is left open.
\end{example}

\section{Catalogue}\label{catalogue}
The rows are in the order of \texttt{example(i,5)}. The columns $\deg S,g(S)$ refer to the Segre embedding and $(n,q,t)$ to Proposition~\ref{normal}. In each row $60-n-q+t=3$. For the Pl\"ucker class $A=A_S$ of Theorem~\ref{main} we give $(DA,A^2)$. Since $A_S=\gamma+(b+3)D$, Proposition~\ref{integral} gives
\[
             D^2=2,\qquad DA=2(b+3),\qquad A^2=2(b+3)^2-d/2 ,
\]
the intersection matrix of $\Pic(Y)$ in the basis $D,A$ for a very general member.

In the last column a dash indicates a representative from Table~\ref{firsttable}. The arrows give the links of Section~\ref{comparisons}. For instance, $\mathrm D\to10$ in row 9 separates a double point of ID~9 to give ID~10, whereas $\mathrm D\leftarrow12$ in row 13 starts from ID~12.
\FloatBarrier
\begin{table}[!ht]\centering
\caption{Plane presentations of rational sections for $28\leq d\leq 44$.}\label{cat1}
\fontsize{9}{10.6}\selectfont\setlength{\tabcolsep}{2.7pt}\renewcommand{\arraystretch}{1.06}
\begin{tabular*}{\linewidth}{@{\extracolsep{\fill}}rrlrrccl@{}}
\toprule
ID&$d$&Plane presentation&$\deg S$&$g(S)$&$(n,q,t)$&$(DA,A^2)$&Link\\
\midrule
1&28&$(1,2;\,(0,1)^{4})$&5&1&$(15,44,2)$&$(10,36)$&$\mathrm{R}_0\!\rightarrow\!2$\\
2&28&$(1,4;\,(0,1)^{12})$&13&6&$(35,30,8)$&$(14,84)$&--\\
3&28&$(1,6;\,(0,1)^{24})$&25&15&$(63,12,18)$&$(18,148)$&$\mathrm{R}_0\!\leftarrow\!2$\\
\addlinespace[2.2pt]
4&32&$(1,1;\,(0,1))$&3&0&$(9,48,0)$&$(8,16)$&$\mathrm{R}_0\!\rightarrow\!5$\\
5&32&$(1,3;\,(0,1)^{7})$&9&3&$(25,36,4)$&$(12,56)$&--\\
6&32&$(1,5;\,(0,1)^{17})$&19&10&$(49,20,12)$&$(16,112)$&$\mathrm{R}_0\!\leftarrow\!5$\\
7&32&$(1,7;\,(0,3)\,(0,1)^{26})$&29&18&$(69,6,18)$&$(20,184)$&$\mathrm{L}\!\leftarrow\!6$\\
\addlinespace[2.2pt]
8&36&$(1,2;\,(0,1)^{3})$&6&1&$(17,41,1)$&$(10,32)$&$\mathrm{R}_0\!\rightarrow\!10$\\
9&36&$(1,4;\,(0,2)\,(0,1)^{9})$&12&5&$(31,31,5)$&$(14,80)$&$\mathrm{D}\!\rightarrow\!10$\\
10&36&$(1,4;\,(0,1)^{11})$&14&6&$(37,27,7)$&$(14,80)$&--\\
11&36&$(1,6;\,(0,3)\,(0,1)^{18})$&22&12&$(53,15,11)$&$(18,144)$&$\mathrm{T}\!\rightarrow\!12$\\
12&36&$(1,6;\,(0,2)\,(0,1)^{21})$&24&14&$(59,13,15)$&$(18,144)$&$\mathrm{R}_0\!\leftarrow\!9$\\
13&36&$(1,6;\,(0,1)^{23})$&26&15&$(65,9,17)$&$(18,144)$&$\mathrm{D}\!\leftarrow\!12$\\
\addlinespace[2.2pt]
14&40&$(1,3;\,(0,1)^{6})$&10&3&$(27,33,3)$&$(12,52)$&--\\
15&40&$(1,5;\,(0,3)\,(0,1)^{11})$&16&7&$(39,23,5)$&$(16,108)$&$\mathrm{T}\!\rightarrow\!16$\\
16&40&$(1,5;\,(0,2)\,(0,1)^{14})$&18&9&$(45,21,9)$&$(16,108)$&$\mathrm{D}\!\rightarrow\!17$\\
17&40&$(1,5;\,(0,1)^{16})$&20&10&$(51,17,11)$&$(16,108)$&$\mathrm{R}_0\!\leftarrow\!14$\\
18&40&$(1,7;\,(0,3)^{2}\,(0,1)^{20})$&26&15&$(59,9,11)$&$(20,180)$&$\mathrm{T}\!\rightarrow\!19$\\
19&40&$(1,7;\,(0,3)\,(0,2)\,(0,1)^{23})$&28&17&$(65,7,15)$&$(20,180)$&$\mathrm{D}\!\rightarrow\!20$\\
20&40&$(1,7;\,(0,3)\,(0,1)^{25})$&30&18&$(71,3,17)$&$(20,180)$&$\mathrm{R}_0\!\leftarrow\!15$\\
21&40&$(1,7;\,(0,2)^{2}\,(0,1)^{26})$&30&19&$(71,5,19)$&$(20,180)$&$\mathrm{D}\!\rightarrow\!22$\\
22&40&$(1,7;\,(0,2)\,(0,1)^{28})$&32&20&$(77,1,21)$&$(20,180)$&$\mathrm{T}\!\leftarrow\!20$\\
\addlinespace[2.2pt]
23&44&$(1,2;\,(0,1)^{2})$&7&1&$(19,38,0)$&$(10,28)$&$\mathrm{R}_0\!\rightarrow\!26$\\
24&44&$(1,4;\,(0,3)\,(0,1)^{5})$&11&3&$(27,30,0)$&$(14,76)$&$\mathrm{T}\!\rightarrow\!25$\\
25&44&$(1,4;\,(0,2)\,(0,1)^{8})$&13&5&$(33,28,4)$&$(14,76)$&$\mathrm{D}\!\rightarrow\!26$\\
26&44&$(1,4;\,(0,1)^{10})$&15&6&$(39,24,6)$&$(14,76)$&--\\
27&44&$(1,6;\,(0,3)^{2}\,(0,1)^{12})$&19&9&$(43,18,4)$&$(18,140)$&$\mathrm{T}\!\rightarrow\!28$\\
28&44&$(1,6;\,(0,3)\,(0,2)\,(0,1)^{15})$&21&11&$(49,16,8)$&$(18,140)$&$\mathrm{D}\!\rightarrow\!29$\\
29&44&$(1,6;\,(0,3)\,(0,1)^{17})$&23&12&$(55,12,10)$&$(18,140)$&$\mathrm{R}_0\!\leftarrow\!24$\\
30&44&$(1,6;\,(0,2)^{2}\,(0,1)^{18})$&23&13&$(55,14,12)$&$(18,140)$&$\mathrm{T}\!\leftarrow\!28$\\
31&44&$(1,6;\,(0,2)\,(0,1)^{20})$&25&14&$(61,10,14)$&$(18,140)$&$\mathrm{D}\!\leftarrow\!30$\\
32&44&$(1,6;\,(0,1)^{22})$&27&15&$(67,6,16)$&$(18,140)$&$\mathrm{D}\!\leftarrow\!31$\\
33&44&$(1,8;\,(0,3)^{3}\,(0,1)^{23})$&31&19&$(67,2,12)$&$(22,220)$&$\mathrm{L}\!\leftarrow\!27$\\
\bottomrule
\end{tabular*}
\end{table}
\begin{table}[p]\centering
\caption{Plane presentations of rational sections for $48\leq d\leq 56$.}\label{cat2}
\fontsize{9}{10.6}\selectfont\setlength{\tabcolsep}{2.7pt}\renewcommand{\arraystretch}{1.12}
\begin{tabular*}{\linewidth}{@{\extracolsep{\fill}}rrlrrccl@{}}
\toprule
ID&$d$&Plane presentation&$\deg S$&$g(S)$&$(n,q,t)$&$(DA,A^2)$&Link\\
\midrule
34&48&$(1,3;\,(0,2)\,(0,1)^{3})$&9&2&$(23,34,0)$&$(12,48)$&$\mathrm{D}\!\rightarrow\!35$\\
35&48&$(1,3;\,(0,1)^{5})$&11&3&$(29,30,2)$&$(12,48)$&--\\
36&48&$(1,5;\,(0,3)\,(0,2)\,(0,1)^{8})$&15&6&$(35,24,2)$&$(16,104)$&$\mathrm{T}\!\rightarrow\!38$\\
37&48&$(1,5;\,(0,3)\,(0,1)^{10})$&17&7&$(41,20,4)$&$(16,104)$&$\mathrm{D}\!\leftarrow\!36$\\
38&48&$(1,5;\,(0,2)^{2}\,(0,1)^{11})$&17&8&$(41,22,6)$&$(16,104)$&$\mathrm{D}\!\rightarrow\!39$\\
39&48&$(1,5;\,(0,2)\,(0,1)^{13})$&19&9&$(47,18,8)$&$(16,104)$&$\mathrm{R}_0\!\leftarrow\!34$\\
40&48&$(1,5;\,(0,1)^{15})$&21&10&$(53,14,10)$&$(16,104)$&$\mathrm{D}\!\leftarrow\!39$\\
41&48&$(1,7;\,(0,3)^{3}\,(0,1)^{14})$&23&12&$(49,12,4)$&$(20,176)$&$\mathrm{T}\!\rightarrow\!42$\\
42&48&$(1,7;\,(0,3)^{2}\,(0,2)\,(0,1)^{17})$&25&14&$(55,10,8)$&$(20,176)$&$\mathrm{T}\!\rightarrow\!44$\\
43&48&$(1,7;\,(0,3)^{2}\,(0,1)^{19})$&27&15&$(61,6,10)$&$(20,176)$&$\mathrm{D}\!\leftarrow\!42$\\
44&48&$(1,7;\,(0,3)\,(0,2)^{2}\,(0,1)^{20})$&27&16&$(61,8,12)$&$(20,176)$&$\mathrm{D}\!\rightarrow\!45$\\
45&48&$(1,7;\,(0,3)\,(0,2)\,(0,1)^{22})$&29&17&$(67,4,14)$&$(20,176)$&$\mathrm{R}_0\!\leftarrow\!36$\\
46&48&$(1,7;\,(0,2)^{3}\,(0,1)^{23})$&29&18&$(67,6,16)$&$(20,176)$&$\mathrm{D}\!\rightarrow\!47$\\
47&48&$(1,7;\,(0,2)^{2}\,(0,1)^{25})$&31&19&$(73,2,18)$&$(20,176)$&$\mathrm{T}\!\leftarrow\!45$\\
\addlinespace[2.2pt]
48&52&$(1,4;\,(0,2)\,(0,1)^{7})$&14&5&$(35,25,3)$&$(14,72)$&$\mathrm{D}\!\rightarrow\!49$\\
49&52&$(1,4;\,(0,1)^{9})$&16&6&$(41,21,5)$&$(14,72)$&--\\
50&52&$(1,6;\,(0,3)^{2}\,(0,2)\,(0,1)^{9})$&18&8&$(39,19,1)$&$(18,136)$&$\mathrm{T}\!\rightarrow\!52$\\
51&52&$(1,6;\,(0,3)^{2}\,(0,1)^{11})$&20&9&$(45,15,3)$&$(18,136)$&$\mathrm{D}\!\leftarrow\!50$\\
52&52&$(1,6;\,(0,3)\,(0,2)^{2}\,(0,1)^{12})$&20&10&$(45,17,5)$&$(18,136)$&$\mathrm{T}\!\rightarrow\!54$\\
53&52&$(1,6;\,(0,3)\,(0,2)\,(0,1)^{14})$&22&11&$(51,13,7)$&$(18,136)$&$\mathrm{D}\!\leftarrow\!52$\\
54&52&$(1,6;\,(0,2)^{3}\,(0,1)^{15})$&22&12&$(51,15,9)$&$(18,136)$&$\mathrm{D}\!\rightarrow\!56$\\
55&52&$(1,6;\,(0,3)\,(0,1)^{16})$&24&12&$(57,9,9)$&$(18,136)$&$\mathrm{D}\!\leftarrow\!53$\\
56&52&$(1,6;\,(0,2)^{2}\,(0,1)^{17})$&24&13&$(57,11,11)$&$(18,136)$&$\mathrm{D}\!\rightarrow\!57$\\
57&52&$(1,6;\,(0,2)\,(0,1)^{19})$&26&14&$(63,7,13)$&$(18,136)$&$\mathrm{R}_0\!\leftarrow\!48$\\
58&52&$(1,6;\,(0,1)^{21})$&28&15&$(69,3,15)$&$(18,136)$&$\mathrm{D}\!\leftarrow\!57$\\
59&52&$(1,8;\,(0,3)^{4}\,(0,1)^{17})$&28&16&$(57,5,5)$&$(22,216)$&$\mathrm{T}\!\rightarrow\!60$\\
60&52&$(1,8;\,(0,3)^{3}\,(0,2)\,(0,1)^{20})$&30&18&$(63,3,9)$&$(22,216)$&$\mathrm{T}\!\rightarrow\!61$\\
61&52&$(1,8;\,(0,3)^{2}\,(0,2)^{2}\,(0,1)^{23})$&32&20&$(69,1,13)$&$(22,216)$&$\mathrm{R}_2\!\leftarrow\!51$\\
\addlinespace[2.2pt]
62&56&$(1,3;\,(0,1)^{4})$&12&3&$(31,27,1)$&$(12,44)$&--\\
63&56&$(1,5;\,(0,3)\,(0,2)\,(0,1)^{7})$&16&6&$(37,21,1)$&$(16,100)$&$\mathrm{T}\!\rightarrow\!66$\\
64&56&$(1,5;\,(0,2)^{3}\,(0,1)^{8})$&16&7&$(37,23,3)$&$(16,100)$&$\mathrm{D}\!\rightarrow\!66$\\
65&56&$(1,5;\,(0,3)\,(0,1)^{9})$&18&7&$(43,17,3)$&$(16,100)$&$\mathrm{D}\!\leftarrow\!63$\\
66&56&$(1,5;\,(0,2)^{2}\,(0,1)^{10})$&18&8&$(43,19,5)$&$(16,100)$&$\mathrm{D}\!\rightarrow\!67$\\
67&56&$(1,5;\,(0,2)\,(0,1)^{12})$&20&9&$(49,15,7)$&$(16,100)$&$\mathrm{D}\!\rightarrow\!68$\\
68&56&$(1,5;\,(0,1)^{14})$&22&10&$(55,11,9)$&$(16,100)$&$\mathrm{R}_0\!\leftarrow\!62$\\
69&56&$(1,7;\,(0,3)^{3}\,(0,2)\,(0,1)^{11})$&22&11&$(45,13,1)$&$(20,172)$&$\mathrm{T}\!\rightarrow\!71$\\
70&56&$(1,7;\,(0,3)^{3}\,(0,1)^{13})$&24&12&$(51,9,3)$&$(20,172)$&$\mathrm{D}\!\leftarrow\!69$\\
71&56&$(1,7;\,(0,3)^{2}\,(0,2)^{2}\,(0,1)^{14})$&24&13&$(51,11,5)$&$(20,172)$&$\mathrm{T}\!\rightarrow\!73$\\
72&56&$(1,7;\,(0,3)^{2}\,(0,2)\,(0,1)^{16})$&26&14&$(57,7,7)$&$(20,172)$&$\mathrm{D}\!\leftarrow\!71$\\
73&56&$(1,7;\,(0,3)\,(0,2)^{3}\,(0,1)^{17})$&26&15&$(57,9,9)$&$(20,172)$&$\mathrm{D}\!\rightarrow\!75$\\
74&56&$(1,7;\,(0,3)^{2}\,(0,1)^{18})$&28&15&$(63,3,9)$&$(20,172)$&$\mathrm{D}\!\leftarrow\!72$\\
75&56&$(1,7;\,(0,3)\,(0,2)^{2}\,(0,1)^{19})$&28&16&$(63,5,11)$&$(20,172)$&$\mathrm{D}\!\rightarrow\!77$\\
76&56&$(1,7;\,(0,2)^{4}\,(0,1)^{20})$&28&17&$(63,7,13)$&$(20,172)$&$\mathrm{D}\!\rightarrow\!78$\\
77&56&$(1,7;\,(0,3)\,(0,2)\,(0,1)^{21})$&30&17&$(69,1,13)$&$(20,172)$&$\mathrm{R}_0\!\leftarrow\!63$\\
78&56&$(1,7;\,(0,2)^{3}\,(0,1)^{22})$&30&18&$(69,3,15)$&$(20,172)$&$\mathrm{T}\!\leftarrow\!75$\\
\bottomrule
\end{tabular*}
\end{table}
\begin{table}[p]\centering
\caption{Plane presentations of rational sections for $60\leq d\leq 68$.}\label{cat3}
\fontsize{9}{10.6}\selectfont\setlength{\tabcolsep}{2.7pt}\renewcommand{\arraystretch}{1.12}
\begin{tabular*}{\linewidth}{@{\extracolsep{\fill}}rrlrrccl@{}}
\toprule
ID&$d$&Plane presentation&$\deg S$&$g(S)$&$(n,q,t)$&$(DA,A^2)$&Link\\
\midrule
79&60&$(1,4;\,(0,2)\,(0,1)^{6})$&15&5&$(37,22,2)$&$(14,68)$&$\mathrm{D}\!\rightarrow\!80$\\
80&60&$(1,4;\,(0,1)^{8})$&17&6&$(43,18,4)$&$(14,68)$&--\\
81&60&$(1,6;\,(0,3)^{2}\,(0,2)\,(0,1)^{8})$&19&8&$(41,16,0)$&$(18,132)$&$\mathrm{T}\!\rightarrow\!84$\\
82&60&$(1,6;\,(0,3)\,(0,2)^{3}\,(0,1)^{9})$&19&9&$(41,18,2)$&$(18,132)$&$\mathrm{T}\!\rightarrow\!85$\\
83&60&$(1,6;\,(0,3)^{2}\,(0,1)^{10})$&21&9&$(47,12,2)$&$(18,132)$&$\mathrm{D}\!\leftarrow\!81$\\
84&60&$(1,6;\,(0,3)\,(0,2)^{2}\,(0,1)^{11})$&21&10&$(47,14,4)$&$(18,132)$&$\mathrm{D}\!\leftarrow\!82$\\
85&60&$(1,6;\,(0,2)^{4}\,(0,1)^{12})$&21&11&$(47,16,6)$&$(18,132)$&$\mathrm{D}\!\rightarrow\!87$\\
86&60&$(1,6;\,(0,3)\,(0,2)\,(0,1)^{13})$&23&11&$(53,10,6)$&$(18,132)$&$\mathrm{D}\!\leftarrow\!84$\\
87&60&$(1,6;\,(0,2)^{3}\,(0,1)^{14})$&23&12&$(53,12,8)$&$(18,132)$&$\mathrm{D}\!\rightarrow\!89$\\
88&60&$(1,6;\,(0,3)\,(0,1)^{15})$&25&12&$(59,6,8)$&$(18,132)$&$\mathrm{D}\!\leftarrow\!86$\\
89&60&$(1,6;\,(0,2)^{2}\,(0,1)^{16})$&25&13&$(59,8,10)$&$(18,132)$&$\mathrm{D}\!\rightarrow\!90$\\
90&60&$(1,6;\,(0,2)\,(0,1)^{18})$&27&14&$(65,4,12)$&$(18,132)$&$\mathrm{R}_0\!\leftarrow\!79$\\
91&60&$(1,8;\,(0,3)^{4}\,(0,2)\,(0,1)^{14})$&27&15&$(53,6,2)$&$(22,212)$&$\mathrm{T}\!\rightarrow\!93$\\
92&60&$(1,8;\,(0,3)^{4}\,(0,1)^{16})$&29&16&$(59,2,4)$&$(22,212)$&$\mathrm{D}\!\leftarrow\!91$\\
93&60&$(1,8;\,(0,3)^{3}\,(0,2)^{2}\,(0,1)^{17})$&29&17&$(59,4,6)$&$(22,212)$&$\mathrm{T}\!\rightarrow\!94$\\
94&60&$(1,8;\,(0,3)^{2}\,(0,2)^{3}\,(0,1)^{20})$&31&19&$(65,2,10)$&$(22,212)$&$\mathrm{R}_2\!\leftarrow\!81$\\
\addlinespace[2.2pt]
95&64&$(1,3;\,(0,1)^{3})$&13&3&$(33,24,0)$&$(12,40)$&--\\
96&64&$(1,5;\,(0,3)\,(0,2)\,(0,1)^{6})$&17&6&$(39,18,0)$&$(16,96)$&$\mathrm{T}\!\rightarrow\!99$\\
97&64&$(1,5;\,(0,2)^{3}\,(0,1)^{7})$&17&7&$(39,20,2)$&$(16,96)$&$\mathrm{D}\!\rightarrow\!99$\\
98&64&$(1,5;\,(0,3)\,(0,1)^{8})$&19&7&$(45,14,2)$&$(16,96)$&$\mathrm{D}\!\leftarrow\!96$\\
99&64&$(1,5;\,(0,2)^{2}\,(0,1)^{9})$&19&8&$(45,16,4)$&$(16,96)$&$\mathrm{D}\!\rightarrow\!100$\\
100&64&$(1,5;\,(0,2)\,(0,1)^{11})$&21&9&$(51,12,6)$&$(16,96)$&$\mathrm{D}\!\rightarrow\!101$\\
101&64&$(1,5;\,(0,1)^{13})$&23&10&$(57,8,8)$&$(16,96)$&$\mathrm{R}_0\!\leftarrow\!95$\\
102&64&$(1,7;\,(0,3)^{3}\,(0,2)\,(0,1)^{10})$&23&11&$(47,10,0)$&$(20,168)$&$\mathrm{T}\!\rightarrow\!105$\\
103&64&$(1,7;\,(0,3)^{2}\,(0,2)^{3}\,(0,1)^{11})$&23&12&$(47,12,2)$&$(20,168)$&$\mathrm{T}\!\rightarrow\!106$\\
104&64&$(1,7;\,(0,3)^{3}\,(0,1)^{12})$&25&12&$(53,6,2)$&$(20,168)$&$\mathrm{D}\!\leftarrow\!102$\\
105&64&$(1,7;\,(0,3)^{2}\,(0,2)^{2}\,(0,1)^{13})$&25&13&$(53,8,4)$&$(20,168)$&$\mathrm{D}\!\leftarrow\!103$\\
106&64&$(1,7;\,(0,3)\,(0,2)^{4}\,(0,1)^{14})$&25&14&$(53,10,6)$&$(20,168)$&$\mathrm{D}\!\rightarrow\!108$\\
107&64&$(1,7;\,(0,3)^{2}\,(0,2)\,(0,1)^{15})$&27&14&$(59,4,6)$&$(20,168)$&$\mathrm{D}\!\leftarrow\!105$\\
108&64&$(1,7;\,(0,3)\,(0,2)^{3}\,(0,1)^{16})$&27&15&$(59,6,8)$&$(20,168)$&$\mathrm{R}_2\!\leftarrow\!96$\\
109&64&$(1,7;\,(0,2)^{5}\,(0,1)^{17})$&27&16&$(59,8,10)$&$(20,168)$&$\mathrm{T}\!\leftarrow\!106$\\
110&64&$(1,7;\,(0,3)\,(0,2)^{2}\,(0,1)^{18})$&29&16&$(65,2,10)$&$(20,168)$&$\mathrm{D}\!\leftarrow\!108$\\
111&64&$(1,7;\,(0,2)^{4}\,(0,1)^{19})$&29&17&$(65,4,12)$&$(20,168)$&$\mathrm{D}\!\leftarrow\!109$\\
\addlinespace[2.2pt]
112&68&$(1,4;\,(0,2)\,(0,1)^{5})$&16&5&$(39,19,1)$&$(14,64)$&$\mathrm{D}\!\rightarrow\!113$\\
113&68&$(1,4;\,(0,1)^{7})$&18&6&$(45,15,3)$&$(14,64)$&--\\
114&68&$(1,6;\,(0,3)\,(0,2)^{3}\,(0,1)^{8})$&20&9&$(43,15,1)$&$(18,128)$&$\mathrm{T}\!\rightarrow\!118$\\
115&68&$(1,6;\,(0,2)^{5}\,(0,1)^{9})$&20&10&$(43,17,3)$&$(18,128)$&$\mathrm{D}\!\rightarrow\!118$\\
116&68&$(1,6;\,(0,3)^{2}\,(0,1)^{9})$&22&9&$(49,9,1)$&$(18,128)$&$\mathrm{T}\!\rightarrow\!119$\\
117&68&$(1,6;\,(0,3)\,(0,2)^{2}\,(0,1)^{10})$&22&10&$(49,11,3)$&$(18,128)$&$\mathrm{D}\!\leftarrow\!114$\\
118&68&$(1,6;\,(0,2)^{4}\,(0,1)^{11})$&22&11&$(49,13,5)$&$(18,128)$&$\mathrm{D}\!\rightarrow\!120$\\
119&68&$(1,6;\,(0,3)\,(0,2)\,(0,1)^{12})$&24&11&$(55,7,5)$&$(18,128)$&$\mathrm{D}\!\leftarrow\!117$\\
120&68&$(1,6;\,(0,2)^{3}\,(0,1)^{13})$&24&12&$(55,9,7)$&$(18,128)$&$\mathrm{D}\!\rightarrow\!122$\\
121&68&$(1,6;\,(0,3)\,(0,1)^{14})$&26&12&$(61,3,7)$&$(18,128)$&$\mathrm{D}\!\leftarrow\!119$\\
122&68&$(1,6;\,(0,2)^{2}\,(0,1)^{15})$&26&13&$(61,5,9)$&$(18,128)$&$\mathrm{D}\!\rightarrow\!123$\\
123&68&$(1,6;\,(0,2)\,(0,1)^{17})$&28&14&$(67,1,11)$&$(18,128)$&$\mathrm{R}_0\!\leftarrow\!112$\\
124&68&$(1,8;\,(0,3)^{4}\,(0,2)\,(0,1)^{13})$&28&15&$(55,3,1)$&$(22,208)$&$\mathrm{T}\!\rightarrow\!126$\\
125&68&$(1,8;\,(0,3)^{3}\,(0,2)^{3}\,(0,1)^{14})$&28&16&$(55,5,3)$&$(22,208)$&$\mathrm{T}\!\rightarrow\!127$\\
126&68&$(1,8;\,(0,3)^{3}\,(0,2)^{2}\,(0,1)^{16})$&30&17&$(61,1,5)$&$(22,208)$&$\mathrm{D}\!\leftarrow\!125$\\
127&68&$(1,8;\,(0,3)^{2}\,(0,2)^{4}\,(0,1)^{17})$&30&18&$(61,3,7)$&$(22,208)$&$\mathrm{T}\!\rightarrow\!128$\\
128&68&$(1,8;\,(0,3)\,(0,2)^{5}\,(0,1)^{20})$&32&20&$(67,1,11)$&$(22,208)$&$\mathrm{R}_2\!\leftarrow\!114$\\
\bottomrule
\end{tabular*}
\end{table}
\begin{table}[p]\centering
\caption{Plane presentations of rational sections for $72\leq d\leq 80$.}\label{cat4}
\fontsize{9}{10.6}\selectfont\setlength{\tabcolsep}{2.7pt}\renewcommand{\arraystretch}{1.12}
\begin{tabular*}{\linewidth}{@{\extracolsep{\fill}}rrlrrccl@{}}
\toprule
ID&$d$&Plane presentation&$\deg S$&$g(S)$&$(n,q,t)$&$(DA,A^2)$&Link\\
\midrule
129&72&$(1,5;\,(0,2)^{3}\,(0,1)^{6})$&18&7&$(41,17,1)$&$(16,92)$&$\mathrm{D}\!\rightarrow\!131$\\
130&72&$(1,5;\,(0,3)\,(0,1)^{7})$&20&7&$(47,11,1)$&$(16,92)$&$\mathrm{T}\!\rightarrow\!132$\\
131&72&$(1,5;\,(0,2)^{2}\,(0,1)^{8})$&20&8&$(47,13,3)$&$(16,92)$&--\\
132&72&$(1,5;\,(0,2)\,(0,1)^{10})$&22&9&$(53,9,5)$&$(16,92)$&$\mathrm{D}\!\leftarrow\!131$\\
133&72&$(1,5;\,(0,1)^{12})$&24&10&$(59,5,7)$&$(16,92)$&$\mathrm{D}\!\leftarrow\!132$\\
134&72&$(1,7;\,(0,3)^{2}\,(0,2)^{3}\,(0,1)^{10})$&24&12&$(49,9,1)$&$(20,164)$&$\mathrm{T}\!\rightarrow\!138$\\
135&72&$(1,7;\,(0,3)\,(0,2)^{5}\,(0,1)^{11})$&24&13&$(49,11,3)$&$(20,164)$&$\mathrm{T}\!\rightarrow\!139$\\
136&72&$(1,7;\,(0,3)^{3}\,(0,1)^{11})$&26&12&$(55,3,1)$&$(20,164)$&$\mathrm{T}\!\rightarrow\!140$\\
137&72&$(1,7;\,(0,3)^{2}\,(0,2)^{2}\,(0,1)^{12})$&26&13&$(55,5,3)$&$(20,164)$&$\mathrm{D}\!\leftarrow\!134$\\
138&72&$(1,7;\,(0,3)\,(0,2)^{4}\,(0,1)^{13})$&26&14&$(55,7,5)$&$(20,164)$&$\mathrm{D}\!\leftarrow\!135$\\
139&72&$(1,7;\,(0,2)^{6}\,(0,1)^{14})$&26&15&$(55,9,7)$&$(20,164)$&$\mathrm{R}_3\!\leftarrow\!129$\\
140&72&$(1,7;\,(0,3)^{2}\,(0,2)\,(0,1)^{14})$&28&14&$(61,1,5)$&$(20,164)$&$\mathrm{D}\!\leftarrow\!137$\\
141&72&$(1,7;\,(0,3)\,(0,2)^{3}\,(0,1)^{15})$&28&15&$(61,3,7)$&$(20,164)$&$\mathrm{D}\!\leftarrow\!138$\\
142&72&$(1,7;\,(0,2)^{5}\,(0,1)^{16})$&28&16&$(61,5,9)$&$(20,164)$&$\mathrm{D}\!\leftarrow\!139$\\
143&72&$(1,7;\,(0,2)^{4}\,(0,1)^{18})$&30&17&$(67,1,11)$&$(20,164)$&$\mathrm{D}\!\leftarrow\!142$\\
\addlinespace[2.2pt]
144&76&$(1,4;\,(0,2)\,(0,1)^{4})$&17&5&$(41,16,0)$&$(14,60)$&$\mathrm{D}\!\rightarrow\!145$\\
145&76&$(1,4;\,(0,1)^{6})$&19&6&$(47,12,2)$&$(14,60)$&--\\
146&76&$(1,6;\,(0,2)^{6}\,(0,1)^{6})$&19&9&$(39,18,0)$&$(18,124)$&$\mathrm{D}\!\rightarrow\!148$\\
147&76&$(1,6;\,(0,3)\,(0,2)^{3}\,(0,1)^{7})$&21&9&$(45,12,0)$&$(18,124)$&$\mathrm{T}\!\rightarrow\!151$\\
148&76&$(1,6;\,(0,2)^{5}\,(0,1)^{8})$&21&10&$(45,14,2)$&$(18,124)$&$\mathrm{D}\!\rightarrow\!151$\\
149&76&$(1,6;\,(0,3)^{2}\,(0,1)^{8})$&23&9&$(51,6,0)$&$(18,124)$&$\mathrm{T}\!\rightarrow\!152$\\
150&76&$(1,6;\,(0,3)\,(0,2)^{2}\,(0,1)^{9})$&23&10&$(51,8,2)$&$(18,124)$&$\mathrm{D}\!\leftarrow\!147$\\
151&76&$(1,6;\,(0,2)^{4}\,(0,1)^{10})$&23&11&$(51,10,4)$&$(18,124)$&$\mathrm{D}\!\rightarrow\!153$\\
152&76&$(1,6;\,(0,3)\,(0,2)\,(0,1)^{11})$&25&11&$(57,4,4)$&$(18,124)$&$\mathrm{D}\!\leftarrow\!150$\\
153&76&$(1,6;\,(0,2)^{3}\,(0,1)^{12})$&25&12&$(57,6,6)$&$(18,124)$&$\mathrm{D}\!\rightarrow\!154$\\
154&76&$(1,6;\,(0,2)^{2}\,(0,1)^{14})$&27&13&$(63,2,8)$&$(18,124)$&$\mathrm{R}_1\!\leftarrow\!144$\\
155&76&$(1,8;\,(0,3)^{3}\,(0,2)^{4}\,(0,1)^{11})$&27&15&$(51,6,0)$&$(22,204)$&$\mathrm{T}\!\rightarrow\!157$\\
156&76&$(1,8;\,(0,3)^{3}\,(0,2)^{3}\,(0,1)^{13})$&29&16&$(57,2,2)$&$(22,204)$&$\mathrm{D}\!\leftarrow\!155$\\
157&76&$(1,8;\,(0,3)^{2}\,(0,2)^{5}\,(0,1)^{14})$&29&17&$(57,4,4)$&$(22,204)$&$\mathrm{T}\!\rightarrow\!158$\\
158&76&$(1,8;\,(0,3)\,(0,2)^{6}\,(0,1)^{17})$&31&19&$(63,2,8)$&$(22,204)$&$\mathrm{R}_3\!\leftarrow\!147$\\
\addlinespace[2.2pt]
159&80&$(1,5;\,(0,2)^{3}\,(0,1)^{5})$&19&7&$(43,14,0)$&$(16,88)$&$\mathrm{D}\!\rightarrow\!161$\\
160&80&$(1,5;\,(0,3)\,(0,1)^{6})$&21&7&$(49,8,0)$&$(16,88)$&$\mathrm{T}\!\rightarrow\!162$\\
161&80&$(1,5;\,(0,2)^{2}\,(0,1)^{7})$&21&8&$(49,10,2)$&$(16,88)$&--\\
162&80&$(1,5;\,(0,2)\,(0,1)^{9})$&23&9&$(55,6,4)$&$(16,88)$&$\mathrm{D}\!\leftarrow\!161$\\
163&80&$(1,5;\,(0,1)^{11})$&25&10&$(61,2,6)$&$(16,88)$&$\mathrm{D}\!\leftarrow\!162$\\
164&80&$(1,7;\,(0,3)^{2}\,(0,2)^{3}\,(0,1)^{9})$&25&12&$(51,6,0)$&$(20,160)$&$\mathrm{T}\!\rightarrow\!168$\\
165&80&$(1,7;\,(0,3)\,(0,2)^{5}\,(0,1)^{10})$&25&13&$(51,8,2)$&$(20,160)$&$\mathrm{T}\!\rightarrow\!169$\\
166&80&$(1,7;\,(0,2)^{7}\,(0,1)^{11})$&25&14&$(51,10,4)$&$(20,160)$&$\mathrm{D}\!\rightarrow\!169$\\
167&80&$(1,7;\,(0,3)^{2}\,(0,2)^{2}\,(0,1)^{11})$&27&13&$(57,2,2)$&$(20,160)$&$\mathrm{D}\!\leftarrow\!164$\\
168&80&$(1,7;\,(0,3)\,(0,2)^{4}\,(0,1)^{12})$&27&14&$(57,4,4)$&$(20,160)$&$\mathrm{D}\!\leftarrow\!165$\\
169&80&$(1,7;\,(0,2)^{6}\,(0,1)^{13})$&27&15&$(57,6,6)$&$(20,160)$&$\mathrm{D}\!\rightarrow\!170$\\
170&80&$(1,7;\,(0,2)^{5}\,(0,1)^{15})$&29&16&$(63,2,8)$&$(20,160)$&$\mathrm{R}_2\!\leftarrow\!159$\\
\bottomrule
\end{tabular*}
\end{table}
\begin{table}[p]\centering
\caption{Plane presentations of rational sections for $84\leq d\leq 108$.}\label{cat5}
\fontsize{9}{10.6}\selectfont\setlength{\tabcolsep}{2.7pt}\renewcommand{\arraystretch}{1.12}
\begin{tabular*}{\linewidth}{@{\extracolsep{\fill}}rrlrrccl@{}}
\toprule
ID&$d$&Plane presentation&$\deg S$&$g(S)$&$(n,q,t)$&$(DA,A^2)$&Link\\
\midrule
171&84&$(1,4;\,(0,1)^{5})$&20&6&$(49,9,1)$&$(14,56)$&--\\
172&84&$(1,6;\,(0,2)^{5}\,(0,1)^{7})$&22&10&$(47,11,1)$&$(18,120)$&$\mathrm{D}\!\rightarrow\!174$\\
173&84&$(1,6;\,(0,3)\,(0,2)^{2}\,(0,1)^{8})$&24&10&$(53,5,1)$&$(18,120)$&$\mathrm{T}\!\rightarrow\!176$\\
174&84&$(1,6;\,(0,2)^{4}\,(0,1)^{9})$&24&11&$(53,7,3)$&$(18,120)$&$\mathrm{D}\!\rightarrow\!176$\\
175&84&$(1,6;\,(0,3)\,(0,2)\,(0,1)^{10})$&26&11&$(59,1,3)$&$(18,120)$&$\mathrm{D}\!\leftarrow\!173$\\
176&84&$(1,6;\,(0,2)^{3}\,(0,1)^{11})$&26&12&$(59,3,5)$&$(18,120)$&$\mathrm{R}_3\!\leftarrow\!171$\\
177&84&$(1,8;\,(0,3)^{2}\,(0,2)^{6}\,(0,1)^{11})$&28&16&$(53,5,1)$&$(22,200)$&$\mathrm{T}\!\rightarrow\!179$\\
178&84&$(1,8;\,(0,3)^{2}\,(0,2)^{5}\,(0,1)^{13})$&30&17&$(59,1,3)$&$(22,200)$&$\mathrm{D}\!\leftarrow\!177$\\
179&84&$(1,8;\,(0,3)\,(0,2)^{7}\,(0,1)^{14})$&30&18&$(59,3,5)$&$(22,200)$&$\mathrm{T}\!\rightarrow\!180$\\
180&84&$(1,8;\,(0,2)^{8}\,(0,1)^{17})$&32&20&$(65,1,9)$&$(22,200)$&$\mathrm{R}_3\!\leftarrow\!172$\\
\addlinespace[2.2pt]
181&88&$(1,5;\,(0,2)^{2}\,(0,1)^{6})$&22&8&$(51,7,1)$&$(16,84)$&--\\
182&88&$(1,5;\,(0,2)\,(0,1)^{8})$&24&9&$(57,3,3)$&$(16,84)$&$\mathrm{D}\!\leftarrow\!181$\\
183&88&$(1,7;\,(0,3)\,(0,2)^{5}\,(0,1)^{9})$&26&13&$(53,5,1)$&$(20,156)$&$\mathrm{T}\!\rightarrow\!186$\\
184&88&$(1,7;\,(0,2)^{7}\,(0,1)^{10})$&26&14&$(53,7,3)$&$(20,156)$&$\mathrm{D}\!\rightarrow\!186$\\
185&88&$(1,7;\,(0,3)\,(0,2)^{4}\,(0,1)^{11})$&28&14&$(59,1,3)$&$(20,156)$&$\mathrm{D}\!\leftarrow\!183$\\
186&88&$(1,7;\,(0,2)^{6}\,(0,1)^{12})$&28&15&$(59,3,5)$&$(20,156)$&$\mathrm{R}_4\!\leftarrow\!181$\\
\addlinespace[2.2pt]
187&92&$(1,4;\,(0,1)^{4})$&21&6&$(51,6,0)$&$(14,52)$&--\\
188&92&$(1,6;\,(0,2)^{5}\,(0,1)^{6})$&23&10&$(49,8,0)$&$(18,116)$&$\mathrm{D}\!\rightarrow\!190$\\
189&92&$(1,6;\,(0,3)\,(0,2)^{2}\,(0,1)^{7})$&25&10&$(55,2,0)$&$(18,116)$&$\mathrm{L}\!\leftarrow\!187$\\
190&92&$(1,6;\,(0,2)^{4}\,(0,1)^{8})$&25&11&$(55,4,2)$&$(18,116)$&$\mathrm{R}_4\!\leftarrow\!187$\\
191&92&$(1,8;\,(0,3)^{2}\,(0,2)^{6}\,(0,1)^{10})$&29&16&$(55,2,0)$&$(22,196)$&$\mathrm{L}\!\leftarrow\!189$\\
192&92&$(1,8;\,(0,3)\,(0,2)^{8}\,(0,1)^{11})$&29&17&$(55,4,2)$&$(22,196)$&$\mathrm{T}\!\rightarrow\!193$\\
193&92&$(1,8;\,(0,2)^{9}\,(0,1)^{14})$&31&19&$(61,2,6)$&$(22,196)$&$\mathrm{R}_4\!\leftarrow\!188$\\
\addlinespace[2.2pt]
194&96&$(1,5;\,(0,2)^{2}\,(0,1)^{5})$&23&8&$(53,4,0)$&$(16,80)$&--\\
195&96&$(1,7;\,(0,2)^{8}\,(0,1)^{7})$&25&13&$(49,8,0)$&$(20,152)$&$\mathrm{D}\!\rightarrow\!197$\\
196&96&$(1,7;\,(0,3)\,(0,2)^{5}\,(0,1)^{8})$&27&13&$(55,2,0)$&$(20,152)$&$\mathrm{L}\!\leftarrow\!194$\\
197&96&$(1,7;\,(0,2)^{7}\,(0,1)^{9})$&27&14&$(55,4,2)$&$(20,152)$&$\mathrm{R}_5\!\leftarrow\!194$\\
\addlinespace[2.2pt]
198&100&$(1,6;\,(0,2)^{4}\,(0,1)^{7})$&26&11&$(57,1,1)$&$(18,112)$&--\\
199&100&$(1,8;\,(0,3)\,(0,2)^{8}\,(0,1)^{10})$&30&17&$(57,1,1)$&$(22,192)$&$\mathrm{L}\!\leftarrow\!198$\\
200&100&$(1,8;\,(0,2)^{10}\,(0,1)^{11})$&30&18&$(57,3,3)$&$(22,192)$&$\mathrm{L}\!\leftarrow\!198$\\
\addlinespace[2.2pt]
201&104&$(1,7;\,(0,2)^{7}\,(0,1)^{8})$&28&14&$(57,1,1)$&$(20,148)$&--\\
\addlinespace[2.2pt]
202&108&$(1,8;\,(0,2)^{11}\,(0,1)^{8})$&29&17&$(53,4,0)$&$(22,188)$&--\\
\bottomrule
\end{tabular*}
\end{table}
\clearpage

\section*{Acknowledgements}
The author thanks Claude, the AI assistant developed by Anthropic, for its assistance during this work, both on the mathematical side and in the development and testing of the code.


\providecommand{\bysame}{\leavevmode\hbox to3em{\hrulefill}\thinspace}
\providecommand{\MR}{\relax\ifhmode\unskip\space\fi MR }
\providecommand{\MRhref}[2]{%
  \href{http://www.ams.org/mathscinet-getitem?mr=#1}{#2}
}
\providecommand{\href}[2]{#2}

\end{document}